\documentclass[12pt]{amsart}

\usepackage{amsmath,amsthm,amsfonts,amssymb,mathrsfs}%\usepackage{paralist,nicefrac}
\usepackage[all]{xy}

\RequirePackage[dvipsnames,usenames]{color}  %makes the standard dvips color names available

\usepackage[total={6.5in,8.75in}, top=1.2in, left=1.0in, includefoot]{geometry}
\usepackage{amssymb}
\usepackage{latexsym}
\usepackage{amsmath,amsthm}
\usepackage{aeguill}
\usepackage{amssymb}
\usepackage{mathrsfs}
\usepackage{hyperref}
\usepackage{etoolbox}
\usepackage{enumerate}
\usepackage[dvipsnames]{xcolor}
\usepackage{tikz}[2013/12/13]
\usepackage{bbold}

\makeatletter
\pretocmd{\chapter}{\addtocontents{toc}{\protect\addvspace{15\p@}}}{}{}
\pretocmd{\section}{\addtocontents{toc}{\protect\addvspace{3\p@}}}{}{}
\makeatother

\makeatletter
\def\@tocline#1#2#3#4#5#6#7{\relax
  \ifnum #1>\c@tocdepth % then omit
  \else
    \par \addpenalty\@secpenalty\addvspace{#2}%
    \begingroup \hyphenpenalty\@M
    \@ifempty{#4}{%
      \@tempdima\csname r@tocindent\number#1\endcsname\relax
    }{%
      \@tempdima#4\relax
    }%
    \parindent\z@ \leftskip#3\relax \advance\leftskip\@tempdima\relax
    \rightskip\@pnumwidth plus4em \parfillskip-\@pnumwidth
    #5\leavevmode\hskip-\@tempdima
      \ifcase #1
       \or\or \hskip .5em \or \hskip 1em \else \hskip 1.5em \fi%
    #6\nobreak\relax
    \dotfill\hbox to\@pnumwidth{\@tocpagenum{#7}}\par
    \nobreak
    \endgroup
  \fi}
\makeatother
\DeclareSymbolFont{bbold}{U}{bbold}{m}{n}
\DeclareSymbolFontAlphabet{\mathbbold}{bbold}

\newcommand{\Q}{\mathbb Q}
\newcommand{\R}{\mathbb R}

\newcommand{\Gal}{\operatorname{Gal}}
\newcommand{\GL}{\operatorname{GL}}
\newcommand{\SL}{\operatorname{SL}}
\newcommand{\SO}{\operatorname{SO}}

\newcommand{\Spin}{\operatorname{Spin}}

\newcommand{\PGL}{\operatorname{PGL}}
\newcommand{\Ad}{\operatorname{Ad}}
\newcommand{\End}{\operatorname{End}}

\newcommand{\Lie}{\operatorname{Lie}}
\newcommand{\Frob}{\operatorname{Frob}}
\newcommand{\Diff}{\operatorname{Diff}}
\newcommand{\HT}{\operatorname{HT}}
\newcommand{\der}{\mathrm{der}}
\newcommand{\ad}{\mathrm{ad}}
\renewcommand{\ss}{\mathrm{ss}}
\newcommand{\bbG}{\mathbf G}
\newcommand{\bbH}{\mathbf H}
\newcommand{\bbT}{\mathbf T}

\newcommand{\C}{\mathbb C}
\newcommand{\Z}{\mathbb Z}
\newcommand{\Std}{\operatorname{Std}}
\newcommand{\spin}{\operatorname{spin}}

\newcommand{\Sym}{\operatorname{Sym}}

\newcommand{\Hom}{\operatorname{Hom}}

\newtheorem{thm}{Theorem}[section]
\newtheorem{theorem}[thm]{Theorem}

\newtheorem{corollary}[thm]{Corollary}
\newtheorem{prop}[thm]{Proposition}
\newtheorem{lemma}[thm]{Lemma}

\newtheorem{remark}[thm]{Remark}

\theoremstyle{definition}

\newtheorem{definition}[thm]{Definition}

\title[Algebraic monodromy groups of odd and half-spin representations]{On algebraic monodromy groups of odd spin and half-spin representations}
\author{Wonwoong Lee}
\address{Department of
 Mathematics Education, Chonnam National University, Yongbong-ro, Buk-gu, Gwangju 61186, Chonnam Province, South Korea}
\email{dldnjsdnd041@gmail.com}

\begin{document}

\begin{abstract}
We study the $\lambda$-independence of algebraic monodromy groups $\mathbf G_\lambda$ of a connected regular semisimple strictly
compatible system of Galois representations over a totally real field $K$. We prove that, for all but finitely many primes $\lambda$, the conjugacy class of $\mathbf G_\lambda$ is independent of $\lambda$ when the derived monodromy group at one place acts through the $8$-dimensional spin representation of type $B_3$ or the $16$-dimensional half-spin representation of type $D_5$. For the spin representation of type $B_n$ with $n\geq 3$, we obtain $\lambda$-independence for all $\lambda$ lying above a set of rational primes of Dirichlet density one. As a consequence, we prove that the $\lambda$-adic Galois representation attached to a regular algebraic polarized cuspidal automorphic representation of $\mathrm{GL}_8(\mathbb A_{\mathbb Q})$ is absolutely irreducible for all but finitely many $\lambda$.
\end{abstract}

\maketitle

\section{Main Results}

Let $K$ and $E$ be number fields. Let $\Sigma_E$ denote the set of finite places of $E$, and write $\ell$ for the rational prime below $\lambda\in\Sigma_E$. For a semisimple $E$-rational compatible system $$\{\rho_\lambda: \Gal_K \longrightarrow \GL_N(\overline E_{\lambda})\}_{\lambda \in \Sigma_E}$$ of $\Gal_K$ (see Definition~\ref{def:compatible_system}), denote the algebraic monodromy group of $\rho_{\lambda}$ by $\bbG_\lambda$, which is the Zariski closure of the image $\rho_{\lambda}(\Gal_K)$ in $\GL_{N,\overline E_{\lambda}}$. As $\rho_{\lambda}$ is semisimple, $\bbG_{\lambda}$ is a reductive algebraic group. 

We say that a reductive algebraic group $\bbG$ has type $\mathbb X$ if the Dynkin type of the semisimple Lie algebra of $\bbG^{\der}$ is $\mathbb X$. In this paper, $\mathbb X$ is usually $B_n$ or $D_n$, the odd or even orthogonal type. Let $\rho: \Gal_{K} \longrightarrow \GL_V$ be a semisimple Galois representation with the algebraic monodromy group $\bbG$, and let $\mathbb X$ be a Dynkin type and $\rho_\mathbb X$ be an equivalence class of representations of a semisimple Lie algebra of type $\mathbb X$. We say that $\rho$ (or $V$) has type $(\mathbb X,\rho_\mathbb X)$ if $\bbG$ has type $\mathbb X$ and the representation $\Lie \bbG^{\der} \longrightarrow \mathfrak{gl}(V)$ induced by the embedding $\bbG^{\der} \hookrightarrow \GL(V)$ is equivalent to $\rho_\mathbb X$. Equivalently, for the simply connected cover $\bbG^{\rm sc} \longrightarrow \bbG^{\der}$, the representation
\begin{align*}
    \bbG^{\rm sc} \longrightarrow \bbG^{\der} \longrightarrow \GL(V)
\end{align*}
induced by $\rho$ is given by $\rho_\mathbb X$. The embedded image of $\bbG^{\der}$ is determined up to conjugacy by $\rho_{\mathbb X}$. For example, if $(\mathbb X,\rho_\mathbb X)=(A_1 \times A_1,\Std \boxtimes \Sym^2)$, then $\bbG^{\rm sc}=\SL_2 \times \SL_2$ and the representation $\bbG^{\rm sc} \longrightarrow \GL(V)\simeq \GL_6(\C)$ induced by the embedding $\bbG^{\der} \hookrightarrow \GL(V)$ is given by $\Std \boxtimes \Sym^2$. 

It is widely expected that the conjugacy classes of the algebraic monodromy groups of a semisimple $E$-rational compatible system are independent of $\lambda$. A celebrated result of Serre establishes this in the abelian case. Serre also proved the $\lambda$-independence of component groups and formal characters in general, and Hui subsequently established the $\lambda$-independence of formal bi-characters (see Theorem~\ref{thm_formal bi-char indep}). Larsen and Pink established several important results and useful techniques \cite{LP92}, \cite{LP95}, \cite{LP97}, \cite{Pin98}. Hui proved $\lambda$-independence of algebraic monodromy groups for type $\prod_m A_m$ with $m \notin \{1,2,3,5,7,8\}$ (and the condition that the number of $A_4$-factors is at most~$1$) for connected compatible systems that come from the semisimplified \'etale cohomology of smooth projective varieties, and also studied this question for strictly compatible systems attached to regular algebraic polarized cuspidal automorphic representations of $\GL_N$ with $N \leq 6$ \cite{Hui18}, \cite{Hui23a}. For regular connected strictly compatible systems over totally real fields, Hui and the author \cite{HL26} established the $\lambda$-independence of algebraic monodromy groups for rectangular representations (in particular, those of type $A_1$) in which the lengths $2$ and $3$ each occur at most once. Dai investigated $\lambda$-independence of monodromy for $6$-dimensional regular strictly compatible systems of $\Q$ when $\rho_{\lambda_0}$ is Lie-irreducible for some $\lambda_0$ \cite{Dai26a}. More recently, Dai also proved the $\lambda$-independence for a density one set of $\lambda$ for type $(G_2,\Std)$ when the compatible system comes from regular algebraic polarized cuspidal automorphic representations \cite{Dai26b}. Hui and Yu \cite{HY26} studied Galois representations of type $A$ extending the results in \cite{HL26}.

Although rectangular representations were studied extensively in \cite{HL26}, the spin representation for $n\geq2$ lies outside the scope of the $\lambda$-independence results obtained there, since all $n$ of its lengths are equal to $2$. In this paper, we study two types of representations relative to spin representations. 

Consider a representation of type $(B_n,\spin)$. For $n=2$ with $K=\Q$, as $(B_2,\spin)=(C_2,\Std)$, $\lambda$-independence for all but finitely many primes $\lambda$ has been established in \cite[Theorem~1.2(i)]{Hui23b}.
For $n=3$, as a consequence of \cite[Theorem~4.8, Lemma~5.21, Proposition~5.22]{FW25}, it is proven that if $\{\rho_{\lambda}\}_{\lambda}$ is attached to a regular algebraic polarized cuspidal automorphic representation and $\rho_{\lambda_0}$ is of type $(B_3,\spin)$ with some additional assumptions including the strong irreducibility and crystallinity of $\rho_{\lambda_0}$ (see \cite[Theorem~4.8]{FW25} for details), then $\rho_{\lambda}$ is of type $(B_3,\spin)$ for $\lambda$ in a Dirichlet density one set of primes.

The following statement provides the density one $\lambda$-independence of type $(B_n,\spin)$.

% \begin{theorem}\label{thm:main}
% Let $n\geq5$ and let
% \begin{align*}
%  \rho_\lambda:\Gal_\Q\longrightarrow
%  \GL_{2^{n-1}}(\overline E_\lambda),\qquad\lambda\in\Sigma_E,
% \end{align*}
% be a connected semisimple $E$-rational compatible system. Suppose $\rho_{\lambda_0}$ has type $(D_n,\spin^+)$ for some $\lambda_0$. Then there is a set $\mathcal L$ of rational primes of density one such that
% $\rho_\lambda$ has type $(D_n,\spin^+)$ for every $\ell\in\mathcal L$ and every $\lambda\mid\ell$. Consequently, $\GL_{2^{n-1}}(\C)$-conjugacy classes of $\bbG_{\lambda,\C}(\C) \subset \GL_{2^{n-1}}(\C)$ are independent of $\lambda$ for $\lambda \mid \ell$ and $\ell \in \mathcal L$. 
% \end{theorem}

% When the given compatible system is strictly compatible and regular, for $n \in \{5,6\}$, we further obtain stronger independence of algebraic monodromy groups for certain cases as follows.

\begin{theorem}\label{thm:main_B_m}
    For $n\geq 3$, let $K$ be a totally real field and
    \begin{align*}
        \{\rho_\lambda:\Gal_K \longrightarrow
 \GL_{2^n}(\overline E_\lambda)\}_{\lambda\in \Sigma_E}
    \end{align*}
be a regular semisimple $E$-rational strictly compatible system of $K$. Suppose $\rho_{\lambda_0}$ has type $(B_n,\spin)$ for some $\lambda_0$. Then there is a Dirichlet density one set of rational primes $\mathcal L$ such that if $\ell \in \mathcal L$ and $\lambda \mid \ell$, then $\rho_{\lambda}$ is of type $(B_n,\spin)$. Consequently, under field isomorphisms $\overline E_{\lambda} \simeq \C$, the algebraic monodromy groups $\bbG_{\lambda,\C}=\bbG_{\lambda} \times_{\overline E_{\lambda}} \C$ are $\GL_{2^n,\C}$-conjugate to each other for all such $\lambda$. 
\end{theorem}

Dai \cite{Dai25} established the irreducibility of $\rho_{\lambda}$ for all but finitely many $\lambda$ when $\{\rho_{\lambda}\}_{\lambda}$ is attached to a regular algebraic polarized cuspidal automorphic representation of
$\GL_8(\mathbb A_{\Q})$, subject to an additional condition on the Hodge--Tate weights. Specifically, if $\rho_{\lambda}$ is of type $(B_3,\spin)$ for infinitely many $\lambda$, it is assumed in \cite{Dai25} that no three distinct Hodge--Tate weights form an arithmetic progression.

We establish $\lambda$-independence of type
$(B_3,\spin)$ for all but finitely many $\lambda$ without assuming automorphy or imposing any numerical condition on the Hodge--Tate weights beyond regularity. This implies irreducibility for all but finitely many $\lambda$.

\begin{theorem}\label{thm:main_B_3}
    Let $K$ be a totally real field and
    \begin{align*}
        \{\rho_\lambda:\Gal_K \longrightarrow
 \GL_{8}(\overline E_\lambda)\}_{\lambda\in \Sigma_E}
    \end{align*}
be a regular semisimple $E$-rational strictly compatible system of $K$. Suppose $\rho_{\lambda_0}$ has type $(B_3,\spin)$ for some $\lambda_0$. Then $\rho_{\lambda}$ is of type $(B_3,\spin)$ for all but finitely many $\lambda$. Consequently, under field isomorphisms $\overline E_{\lambda} \simeq \C$, the algebraic monodromy groups $\bbG_{\lambda,\C}=\bbG_{\lambda} \times_{\overline E_{\lambda}} \C$ are $\GL_{8,\C}$-conjugate to each other for all but finitely many $\lambda$. 
\end{theorem}

Theorem~\ref{thm:main_B_3} allows us to remove the numerical condition on the Hodge--Tate weights in \cite[Theorem~1.1(ii)]{Dai25}.

\begin{corollary}\label{cor:8-dim_automorphic_irreducibility}
    Let 
    \begin{align*}
        \{\rho_{\pi,\lambda}:\Gal_\Q\longrightarrow
 \GL_{8}(\overline E_\lambda)\}_{\lambda\in \Sigma_E}
    \end{align*}
    be an 8-dimensional $E$-rational strictly compatible system attached to a regular algebraic polarized cuspidal automorphic representation $\pi$ of $\GL_8(\mathbb A_{\Q})$. Then $\rho_{\pi,\lambda}$ is irreducible for all but finitely many $\lambda \in \Sigma_E$.
\end{corollary}

Unlike the odd spin representation of type $B_n$, the even spin representation of type $D_n$ decomposes into two irreducible subrepresentations, called the half-spin representations $\spin^+$ and $\spin^-$. We also establish $\lambda$-independence of the half-spin representation of type $D_5$ as follows.

\begin{theorem}\label{thm:main_D_5}
    Let $K$ be a totally real field and
    \begin{align*}
        \{\rho_\lambda:\Gal_K \longrightarrow
 \GL_{16}(\overline E_\lambda)\}_{\lambda\in \Sigma_E}
    \end{align*}
be a regular semisimple $E$-rational strictly compatible system of $K$. Suppose $\rho_{\lambda_0}$ has type $(D_5,\spin^+)$ for some $\lambda_0$. Then $\rho_{\lambda}$ is of type $(D_5,\spin^+)$ for all but finitely many $\lambda$. Consequently, under field isomorphisms $\overline E_{\lambda} \simeq \C$, the algebraic monodromy groups $\bbG_{\lambda,\C}=\bbG_{\lambda} \times_{\overline E_{\lambda}} \C$ are $\GL_{16,\C}$-conjugate to each other for all but finitely many $\lambda$. 
% \item[\normalfont(c)]\label{item:six_HT} Suppose $n=6$ and the Hodge--Tate weights is given by a multiset of the form
% \begin{align*}
%     {\rm HT}=\left\{b+\frac12\sum_{i=1}^6\epsilon_i a_i: \epsilon_i\in\{1,-1\},\ \prod_i\epsilon_i=1\right\}
% \end{align*}
% for some $b,a_1,\ldots,a_6 \in \Q$. Assume that for any subset $I \subset \{1,2,\ldots,6\}$ with $|I|=3$, the 36 numbers $\epsilon_i a_i + \eta_j a_j$ for $i \in I$, $j \in \{1,2,\ldots,6\} \setminus I$, and $\epsilon_i,\eta_j \in \{\pm1\}$ are distinct. Then the same conclusion as in Theorem~\ref{thm:main} holds for all but finitely many~$\lambda$.
\end{theorem}

Without loss of generality, the half-spin representation $\spin^+$ can be replaced by $\spin^-$.

\smallskip

The present paper is organized as follows. We recall some basic facts about compatible systems, formal characters, and the Hodge--Tate cocharacter in \S~\ref{sec:preliminaries}. In \S~\ref{sec:Formal_character_of_half-spin_repns}, we classify the representations of a semisimple group whose formal character coincides with that of $(D_n,\spin^+)$. In \S~\ref{sec:potential_automorphy}, we extend a potential automorphy result for certain three-dimensional regular representations with algebraic monodromy $\SO_3$ to
representations of arbitrary dimension $d$ with algebraic monodromy group contained in $\SO_d$. This will be used to exclude proper simple factors of type $B_m$ and $D_m$ in \S~\ref{sec:exclusion_of_simple_factors}. To prove the main results in \S~\ref{sec:proof_of_main_results}, we first determine the possible types using either the classification of rectangular representations or the classification obtained in \S~\ref{sec:Formal_character_of_half-spin_repns}. We then apply the results of \S~\ref{sec:exclusion_of_simple_factors} to rule out all but the desired types.

% In each of the main results, $\lambda$-independence of the conjugacy classes of the algebraic monodromy groups follows from \cite[Corollary~3.9]{Hui18}.

\noindent\textbf{Important Remark.}
    After the first version of this paper appeared, OpenAI announced a proof of the $\lambda$-independence of the isomorphism classes of the identity components of algebraic monodromy groups for semisimple $E$-rational compatible systems \cite[Theorem~9.21]{OAI26}, assuming purity and integrality (up to a twist). Using this result, the conclusion of Theorem~\ref{thm:main_B_m} holds for every $\lambda$.

    Indeed, we may assume connectedness as in \S~\ref{sec:proof_of_main_results}. As in the proof of Proposition~\ref{prop:simple_factor_B_m_cannat_happen}, choose $N_n$ such that $\Std$ is a subrepresentation of $\Ad^{\otimes N_n}$ for $\SO_{2n+1}$, and put $R_\lambda=\End(\rho_\lambda)^{\otimes N_n}$. By Theorem~\ref{thm:main_B_m}, we may choose $\lambda_1$ lying above a rational prime in $\mathcal L_R$ of Proposition~\ref{prop:SO_potential_automorphy}(a) such that $\rho_{\lambda_1}$ is of type $(B_n,\spin)$. The same construction as in the proof of Proposition~\ref{prop:simple_factor_B_m_cannat_happen} yields a regular subrepresentation $\sigma_{\lambda_1}$ of $R_{\lambda_1}$ with algebraic monodromy group $\SO_{2n+1}$.

    By Proposition~\ref{prop:SO_potential_automorphy}(a), $\sigma_{\lambda_1}$ belongs to a strictly compatible system $\{\sigma_\lambda\}_\lambda$ which becomes automorphic over a finite totally real extension of $K$, after extending the coefficient field $E$ if necessary. Over this extension, the system is pure and integral up to a Tate twist by \cite[Proposition~4.1, Remark~4.2]{ST14}. Since passing to a finite extension does not change the identity component of the algebraic monodromy group, the aforementioned result of OpenAI implies that
    \begin{align*}
        \bbG_{\sigma_\lambda,\C}^{\circ}\simeq \SO_{2n+1,\C}
    \end{align*}
    for every $\lambda$. By Lemma~\ref{lem:rank_0_or_n}(a), we have a surjection
    \begin{align*}
        \bbG_{\lambda,\C}^{\der}\longrightarrow \SO_{2n+1,\C},
    \end{align*}
    which is an isogeny since both groups have rank $n$. Thus $\bbG_\lambda^{\der}$ is of type $B_n$, and the classification of rectangular representations implies that $\rho_\lambda$ is of type $(B_n,\mathrm{spin})$. The conjugacy assertion follows from Lemma~\ref{lem:connected_twist}(b).

\medskip

\section{Preliminaries}\label{sec:preliminaries}

\subsection{Notation and terminology}\label{s3.1}
We collect the notation and terminology that will be used frequently.
\begin{itemize}
    \item $K$: a number field, which will usually be totally real or CM.
    \item $E$: a number field.
    \item $\Sigma_K$: the set of finite places of $K$.
	\item $\Sigma_E$: the set of finite places of $E$.
    \item $v$: an element of $\Sigma_K$
    \item $\lambda$: an element of $\Sigma_E$.
    \item $\ell$: the residue characteristic of $\lambda$.
    \item $K_v$: the $v$-adic completion of $K$.
	\item $E_{\lambda}$: the $\lambda$-adic completion of $E$.
    \item $\overline E_{\lambda}$: an algebraic closure of $E_{\lambda}$.
    \item $\Gal_{K}$: the absolute Galois group $\Gal(\overline K/K)$ equipped with the profinite topology.
		\item $\rho_\lambda:\Gal_{K}\to\GL_n(\overline E_\lambda)$: a \emph{$\lambda$-adic representation} of $K$, i.e., a continuous group homomorphism.
        \item $\overline \rho_{\lambda}$: the semisimplified mod $\lambda$ reduction of a $\lambda$-adic Galois representation $\rho_{\lambda}$.
		\item $\bbG_\lambda$: the \emph{algebraic monodromy group} of $\rho_\lambda$, i.e., the Zariski closure of the Galois image $\rho_\lambda(\Gal_{K})$ in $\GL_{n,\overline E_\lambda}$.
		\item $\iota_\lambda: \overline E_\lambda\to \C$: a field isomorphism for each $\lambda\in\Sigma_E$.
		\item $\bbG_{\lambda,\C}$ (resp. $\bbG_{\rho_\lambda,\C}$): the base change $\bbG_\lambda\times_{\iota_\lambda}\C$ 
		(resp. $\bbG_{\rho_\lambda}\times_{\iota_\lambda}\C$).
		\item $\bbG^{\der}$: the derived group $[\bbG^\circ,\bbG^\circ]$ of the identity component of $\bbG$.
        \item $\bbT_{\lambda}$: the maximal torus of $\bbG_{\lambda}$.
    \item $\mathbb{G}_m$ and $\mathbb{G}_a$: $\mathrm{Spec}(F[x,1/x])$ and $\mathrm{Spec}(F[x])$ for some field $F$.
        \item $\Xi(\rho)$: the formal character (multiset of weights) of a representation $\rho$.
        \item $\varepsilon_{\ell,K}$: the $\ell$-adic cyclotomic character of $\Gal_K$.
        % \item $\supp(\Xi)$: the underlying set of a multiset $\Xi$.
    %\item $G^{\mathrm{der}}$: the derived subgroup of a reductive group $G$.
    %\item $\bbG_{\rho}$: the algebraic monodromy group of a representation $\rho$.
    %\item $\bbG_{\rho,F'}:=\bbG_{\rho} \times_F F'$, where $\bbG_{\rho}$ is the algebraic monodromy group of $\rho$ over a base field $F$ and $F'/F$ is a field extension.
\end{itemize}

\subsection{Compatible systems and formal bi-characters}\label{subsec:compatible_system_and_formal_bi_characters}

A compatible system of $\Gal_{K}$ is a family of Galois representations such that for all but finitely many $v \in \Sigma_K$, the characteristic polynomial of the Frobenius element $\Frob_v$ is independent of $\lambda$ with $v \nmid \ell$. More precisely, it is defined as follows. 

\begin{definition}\label{def:compatible_system}
    A family of ($n$-dimensional) $\lambda$-adic Galois representations indexed by $\Sigma_E$,
    \begin{align}\label{abscs}
        \{\rho_{\lambda}: \Gal_{K} \longrightarrow \mathrm{GL}_n(\overline E_{\lambda})\}_{\lambda\in\Sigma_E},
    \end{align}
    is called an \emph{$E$-rational compatible system}
		if there exist a finite set of primes $S \subset \Sigma_K$ and a polynomial $Q_v(T)\in E[T]$ for each $v\not\in S$ such that
		the following conditions hold.
    \begin{enumerate}
        \item[\normalfont(i)] For each $\lambda\in\Sigma_E$, the representation $\rho_{\lambda}$ is unramified at every $v \not\in S\cup S_{\ell}$, where $S_{\ell}$ is the set of primes of $K$ lying over $\ell$. 
        \item[\normalfont(ii)] For each $\lambda\in\Sigma_E$ and $v \not\in S\cup S_{\ell}$, the characteristic polynomial of $\rho_{\lambda}(\Frob_v)$ satisfies
        \begin{align*}
        \end{align*}
    \end{enumerate}
		The compatible system $\{\rho_\lambda\}$ is said to be \emph{connected} if the algebraic monodromy group $\bbG_{\lambda}$ is connected for all $\lambda$. The compatible system $\{\rho_\lambda\}$ is said to be \emph{semisimple} if each $\rho_\lambda$ is semisimple.
\end{definition}

Note that if $\rho_{\lambda}$ is semisimple, then the algebraic monodromy group $\bbG_{\lambda}$ is reductive. In addition, if $\bbG_{\lambda}$ is connected for some $\lambda$, then it is connected for all $\lambda$ (see Theorem~\ref{thm_formal bi-char indep} below). 

Fix an embedding $\overline E \hookrightarrow \overline E_{\lambda}$. Under the identification
\begin{align*}
    \Hom_{\Q}(K,\overline E) \simeq \Hom_{\Q}(K,\overline E_{\lambda}) = \coprod_{v \mid \ell} \Hom_{\Q_{\ell}}(K_v,\overline E_{\lambda}),
\end{align*}
each embedding $\tau: K \hookrightarrow \overline E$ can be seen as $K_v \hookrightarrow \overline E_{\lambda}$ for some $v \mid \ell$. Thus for each $\tau: K \hookrightarrow \overline E$ and a Hodge--Tate representation $\rho_{\lambda}$, we have $\tau$-Hodge--Tate weights 
\begin{align*}
    \HT_{\tau}(\rho_{\lambda}):=\HT_{\tau}(\rho_{\lambda}|_{\Gal_{K_v}}).
\end{align*}

We say that a compatible system is strictly compatible if it satisfies the following additional compatibility conditions on the Hodge--Tate weights and the semisimplified Weil--Deligne representations.

\begin{definition}
    An $E$-rational compatible system $\{\rho_{\lambda} : \mathrm{Gal}_{K} \to \mathrm{GL}_n(\overline{E}_{\lambda})\}_{\lambda\in\Sigma_E}$ 
		is called a \emph{strictly compatible system} if the following conditions are satisfied.
    \begin{enumerate}
        \item[\normalfont(i)] For each $\lambda\in\Sigma_E$ and $v \mid \ell$, 
the local representation $\rho_{\lambda}|_{\Gal_{K_v}}$ is de Rham, and is further crystalline if $v \not\in S$.
        \item[\normalfont(ii)]  For each embedding $\tau: K\hookrightarrow \overline E$, there is a multiset of $n$ integers $\mathrm{HT}_\tau$
				such that $\mathrm{HT}_{\tau}(\rho_{\lambda})=\mathrm{HT}_{\tau}$ 
				for any $\lambda \in \Sigma_E$ and any $E$-embedding $\overline E \hookrightarrow \overline E_{\lambda}$.
    %\end{enumerate}
    %A weakly compatible system is called a \emph{strictly compatible system} if an extra condition holds.
    %\begin{enumerate}
        \item[\normalfont(iii)] For $\lambda\in\Sigma_E$ and $v \nmid \ell$, the Frobenius-semisimplified Weil-Deligne representation $\iota \mathrm{WD}(\rho_{\lambda}|_{\mathrm{Gal}_{K_v}})^{F-ss}$ is independent of $\lambda$ and the choice of $\iota:\overline{E}_\lambda\xrightarrow{\sim} \C$ extending the fixed embedding $E \hookrightarrow \C$.
    \end{enumerate}
\end{definition}

\begin{definition}
    A $\lambda$-adic representation $\rho_{\lambda} : \mathrm{Gal}_{K} \to \mathrm{GL}_n(\overline{E}_{\lambda})$ is said to be \emph{regular} if it is unramified almost everywhere, $\rho_\lambda$ is de Rham at any $v \mid \ell$,
and $\mathrm{HT}_{\tau}(\rho_\lambda)$ consists of $n$ distinct numbers for any $\tau: K \hookrightarrow \overline E$.
		A strictly compatible system $\{\rho_{\lambda}: \Gal_{K} \to \mathrm{GL}_n(\overline E_{\lambda})\}_{\lambda}$ is said to be \emph{regular} if $\rho_{\lambda}$ is regular for some (and hence all) $\lambda$.
\end{definition}

Tensor products, duals, and direct sums of strictly compatible systems preserve semisimplicity and strict compatibility. In particular, $\{\End(\rho_\lambda) \simeq \rho_{\lambda} \otimes \rho_{\lambda}^{\vee}\}_{\lambda \in \Sigma_E}$ is semisimple and strictly compatible if $\{\rho_{\lambda}\}_{\lambda \in \Sigma_E}$ is semisimple and strictly compatible, respectively.

\medskip

For a connected reductive $\bbG\subset \GL_V$, a formal character is the conjugacy class in $\GL_V$ of a maximal torus $\bbT$ of $\bbG$. A formal bi-character is the conjugacy class in $\GL_V$ of a chain
\begin{align*}
    \bbT^{\der}:=(\bbT \cap \bbG^{\der})^ \circ \subset \bbT,
\end{align*}
where $\bbT$ is a maximal torus. We have the following $\lambda$-independence results on connected components and formal (bi-)characters.

\begin{theorem}\label{thm_formal bi-char indep}
Let $\{\rho_\lambda: \Gal_{K}\longrightarrow\GL_n(\overline E_\lambda)\}_{\lambda \in \Sigma_E}$ be a semisimple $E$-rational compatible system with algebraic monodromy groups $\{\bbG_\lambda\}_{\lambda \in \Sigma_E}$.
    \begin{enumerate}
        \item[\normalfont(a)] \cite{Ser81} The component group $\bbG_{\lambda}/\bbG_{\lambda}^{\circ}$ is independent of $\lambda$. In particular, 
				the connectedness of $\bbG_\lambda$ is independent of $\lambda$.
        \item[\normalfont(b)] \cite{Ser81} The formal character of $\bbG_{\lambda} \subset \mathrm{GL}_{n,\overline E_\lambda}$ is independent of $\lambda$. In particular, the rank of $\bbG_{\lambda}$ is independent of $\lambda$. 
				\item[\normalfont(c)] \cite[Theorem 3.19, Remark 3.22]{Hui13} The formal bi-character of $\bbG_{\lambda} \subset \mathrm{GL}_{n,\overline E_\lambda}$ is independent of $\lambda$. In particular, the formal character of $\bbG_{\lambda}^{\der}\subset\GL_{n,\overline E_\lambda}$ 
				(resp. semisimple rank of $\bbG_\lambda$) is independent of $\lambda$.
    \end{enumerate}
\end{theorem}

\begin{remark}
    The term formal character is abbreviated in various contexts. For example, the multiset of weights (or the formal sum of weights) of a faithful representation $\bbG \hookrightarrow \GL_V$ is also called the formal character. If we consider $\bbG$ as a closed subgroup of $\GL_V$, then it is said to be the formal character of $\bbG$. If $\rho$ is a Galois representation with the algebraic monodromy group $\bbG \subseteq \GL_V$, then the formal character of $\rho$ denotes the formal character of the faithful representation $\bbG \hookrightarrow \GL_V$. As we consider representations over an algebraically closed field with characteristic zero, all of these notions are equivalent.
\end{remark}

\begin{definition}\label{def:rectangular_formal_character}
For $d\in\Z_{\geq 0}$, define $Z_d:=\{-d,-d+2,-d+4,...,d-2,d\}\subset\Z$.
Let $V_\R$ be an $n$-dimensional real vector space.
\begin{enumerate}
\item[\normalfont(a)] A subset $\Xi\subset V_\R$ is said to be 
\emph{rectangular} if there is an $\R$-isomorphism $\iota:V_\R\to \R^n$ such that 
$\iota(\Xi)=Z_{d_1}\times Z_{d_2}\times\cdots\times Z_{d_n}$
for some $(d_1,d_2,...,d_n)\in\Z_{\geq0}^n$.  
\item[\normalfont(b)] If moreover $d_1=d_2=\cdots=d_n$, then $\Xi$ is said to be \emph{hypercubic}
and $\ell=d_1+1$ is called the \emph{length} of $\Xi$.
\end{enumerate}
\end{definition}

\begin{definition}\label{def:rectangular_representation}
Let $\rho:\Gal_{K}\longrightarrow \GL(V)$ be a finite dimensional Galois representation of $\Q$. We say that $\rho$ is rectangular (resp. hypercubic) if the formal character of the derived part of the algebraic monodromy group $\bbG^{\der}$ is multiplicity-free and rectangular (resp. hypercubic). We say that a compatible system $\{\rho_{\lambda}\}_{\lambda}$ is rectangular if $\rho_{\lambda}$ is rectangular for some (and hence all) $\lambda$.
\end{definition}

Odd and even spin representations are typical examples of rectangular (more precisely, hypercubic) representations. Rectangular representations are completely classified in \cite[Theorem~1.1]{HL26}.

\smallskip

We close this subsection by recording the following well-known lemma which will be useful in studying a representation of type $B_n$. Specifically, it will be used in the proof of Proposition~\ref{prop:simple_factor_B_m_cannat_happen}.

\begin{lemma}\label{lem:faithful_self-dual_repn_tensor}
    Let $\bbG$ be a reductive algebraic group over an algebraically closed field of characteristic zero, and let $V$ be a faithful self-dual representation of $\bbG$. Then every irreducible representation of $\bbG$ is a subrepresentation of $V^{\otimes N}$ for some $N\geq 0$.
\end{lemma}

\begin{proof}
    See, for example, \cite[Lemma~6.32]{SFFK23}.
\end{proof}

\subsection{Hodge--Tate cocharacter}\label{subsec:Hodge-Tate_cocharacter}

Let $\rho_{\lambda}: \Gal_{K} \longrightarrow \GL(V_{\lambda})$ be a Hodge--Tate representation with connected reductive algebraic monodromy group $\bbG_{\lambda}$. Formal characters and Hodge--Tate weights of $\rho_{\lambda}$ are related as follows. Let $\C_v$ be the completion of the algebraic closure of $K_v$. An embedding $\tau: K_v \hookrightarrow \overline E_{\lambda}$ extends to an isomorphism $\overline K_v \xrightarrow{\sim} \overline E_{\lambda}$ so that we define $\iota_{\tau}: \overline E_{\lambda} \xrightarrow{\sim} \overline K_v \hookrightarrow \C_v$. Let
\begin{align*}
    V_{\lambda,\C_v}:=V_{\lambda} \otimes_{\overline E_{\lambda}, \iota_{\tau}} \C_{v} = \bigoplus_{i \in \Z} W_i
\end{align*}
be the $\tau$-Hodge--Tate decomposition, where $W_i$ denotes the $\mathbb C_v(-i)$-isotypic component. We define
\begin{align*}
    \mu_{\HT_{\tau}}(\rho_{\lambda}): \mathbb G_m \longrightarrow \GL(V_{\lambda,\C_{v}})
\end{align*}
by $\mu_{\HT_{\tau}}(\rho_{\lambda})(x)|_{W_i}=x^i 1_{W_i}$. By \cite[\S~1.4]{Ser79}, the image is contained in $\bbT_{\lambda}$ (up to conjugation), so we obtain a cocharacter $\mu_{\HT_{\tau}}(\rho_{\lambda}) \in X_*(\bbT_{\lambda})$. This cocharacter is called the Hodge--Tate cocharacter. By \cite[Lemma~1.11]{KS23}, for any algebraic representation $r:\bbG_{\lambda} \longrightarrow \GL_V$, we have $\mu_{\HT_{\tau}}(r \circ \rho_{\lambda})=r \circ \mu_{\HT_{\tau}}(\rho_{\lambda})$.

For a given cocharacter $h: \mathbb G_m \longrightarrow \bbT_{\lambda}$, pullback along $h:\mathbb G_m\longrightarrow\mathbf T_\lambda$ sends each weight $\omega$ to the integer $\langle\omega,h\rangle$, where the resulting weights are counted with multiplicity.
\begin{align*}
    \begin{array}{c}
        \bbT_{\lambda}\text{-weights}\\
        \omega
        \end{array}
        \quad\xrightarrow{\text{pullback by }h}\quad
        \begin{array}{c}
        \mathbb G_m\text{-weights}\\
        \langle\omega,h\rangle
    \end{array}
\end{align*}

On the other hand, by definition, each Hodge--Tate weight is given by $\langle \omega, \mu_{\HT_{\tau}}(\rho_{\lambda})\rangle$ for a weight $\omega$ of $\rho_{\lambda}$. In other words, as multisets, we have
\begin{align*}
    \HT_{\tau}(\rho_{\lambda}) = \{\langle \omega, \mu_{\HT_{\tau}}(\rho_{\lambda})\rangle : \omega \in \Xi(\rho_{\lambda})\}
\end{align*}
and consequently,
\begin{align}\label{eqn:HT_of_r_circ_rho_lambda}
    \HT_{\tau}(r\circ \rho_{\lambda}) = \{\langle \omega, \mu_{\HT_{\tau}}(\rho_{\lambda})\rangle : \omega \in \Xi(r\circ \rho_{\lambda})\}.
\end{align}

\medskip

\section{Formal character of half-spin representations}\label{sec:Formal_character_of_half-spin_repns}

Let $e_1,\ldots,e_n$ be the standard basis of a weight space of type $D_n$, which is a real vector space. The multiset of weights of a half-spin representation, with one choice of the two parities, is given by
\begin{align*}
 \Xi_n^+:=\left\{\frac12(\epsilon_1e_1+\cdots+\epsilon_ne_n): \epsilon_i\in\{1,-1\},\ \prod_i\epsilon_i=1\right\}
\end{align*}
up to linear isomorphism. A half-spin representation is weight multiplicity-free, i.e., its weights have multiplicity one. The root system of $D_n$ is
\begin{align*}
    \Phi_n=\{\pm e_i\pm e_j:1\leq i<j\leq n\}.
\end{align*}
For $n\geq 5$, the automorphism group of this abstract root system is isomorphic to the signed permutation group $(\mathbb Z/2\mathbb Z)^n\rtimes S_n$.

Since the formal bi-character is independent of $\lambda$ (Theorem~\ref{thm_formal bi-char indep}), it is natural to ask which representation types have the formal character that equals $\Xi_n^+$. A direct sum of exterior tensor products of half-spin representations provides such an example. More precisely, if we consider a representation of type
\begin{align}\label{eqn:direct_sum_of_tensor_of_spins}
    \bigg(D_{n_1} \times \cdots \times D_{n_r}, \bigoplus_{\substack{\eta_a \in \{\pm 1\} \\ \eta_1\cdots\eta_r=1 }}(\spin^{\eta_1} \boxtimes \cdots \boxtimes \spin^{\eta_r})\bigg),
\end{align}
where $n_1+\cdots+n_r=n$ and $n_i \geq 2$, then one can easily verify that it has formal character equal to $\Xi_n^+$.
We prove that, for $n\geq 5$, every faithful representation of a connected semisimple group of the formal character $\Xi_n^+$ must be of this form.

\begin{prop}\label{prop:classification}
    Let $n\geq5$. Suppose that $\bbG \subset\GL_V$ is a connected reductive group, $\dim V=2^{n-1}$, and the multiset of weights of $V$ as a $\bbG^{\der}$-representation is isomorphic to $\Xi_n^+$. Then, up to conjugacy, the root system of $\bbG^{\der}$ is given by
    \begin{align*}
        \Phi(\bbG^{\der})=\coprod_{a=1}^r \Phi_D(I_a),\qquad \{1,\ldots,n\}=I_1\amalg\cdots\amalg I_r,\qquad |I_a|\geq2,
    \end{align*}
    where $\Phi_D(I_a)=\{\pm e_i\pm e_j:i,j\in I_a,\ i\neq j\}$ (that is, $\bbG$ is of type $D_{|I_1|} \times \cdots \times D_{|I_r|}$). 
    Moreover, $V$ is the multiplicity-free sum of $2^{r-1}$ irreducible $\bbG^{\der}$-representations $V_{\eta}$ for $\eta=(\eta_a)_{1\leq a\leq r}$ with $\eta_a \in \{\pm 1\}$ and $\prod_{a=1}^r\eta_a=1$. Each irreducible constituent $V_{\eta}$ has type $(D_{|I_1|} \times \cdots \times D_{|I_r|}, \spin^{\eta_1}\boxtimes \cdots \boxtimes \spin^{\eta_r})$ so that it has the weights
    \begin{align}\label{eqn:wts_of_tensor_of_spins}
        \left\{\frac12\sum_{i=1}^{n}\epsilon_i e_i: \ \epsilon_i\in\{\pm 1\},\ \prod_{i\in I_a}\epsilon_i=\eta_a \quad(1\le a\le r) \right\}.
    \end{align}
    In particular, $r=1$ if and only if $V$ has type $(D_n,\spin^+)$.
\end{prop}

Let $\Diff(\Xi_n^+)$ be the multiset of vectors of the form $\omega-\omega'$ for $\omega,\omega' \in \Xi_n^+$. To show Proposition~\ref{prop:classification}, we record the following lemmas.

\begin{lemma}\label{lem:second_moment_of_weights}
    For $n \geq 3$, we have
    \begin{enumerate}
        \item[\normalfont(a)] $\sum_{\omega \in \Xi_n^+} \omega\omega^t = 2^{n-3}I_n$,
        \item[\normalfont(b)] $\{\delta\in \Diff(\Xi_n^+) : \|\delta\|^2=2\}=\Phi_n$ as underlying sets.
    \end{enumerate}
\end{lemma}

\begin{proof}
    (a) Write $\omega=(\omega_1,\ldots,\omega_n)$, $\omega_i \in \{\pm 1/2\}$ for $1\leq i \leq n$. The $(i,j)$-component of the matrix under consideration is $\sum_{\omega \in \Xi_n^+} \omega_i\omega_j$. If $i=j$, then $\omega_i\omega_j=1/4$, so the $(i,j)$-component is $|\Xi_n^+|/4=2^{n-3}$. Suppose $i\neq j$. As $n\geq 3$, we may choose another index $k$ not equal to $i$ and $j$. We partition the set $\Xi_n^+$ by the equivalence
    \begin{align*}
        \omega \sim \omega' \qquad \text{if and only if} \qquad \omega=\omega' \ \text{or} \ \begin{cases}
            \omega_i=-\omega_i', \\ \omega_k=-\omega_k', \\ \omega_a =\omega_a' & \text{if $a \neq i,k$}.
        \end{cases}
    \end{align*}
    Each class has two elements and the sum of $\omega_i\omega_j$ over the class is zero. Hence the $(i,j)$-component is zero in this case.

    (b) It is obvious that the left-hand side is contained in $\Phi_n$. Conversely, for any $\epsilon_i e_i+\epsilon_j e_j$, we may choose $\omega, \omega' \in \Xi_n^+$ such that $\omega_i=-\omega_i'$, $\omega_j=-\omega_j'$, and $\omega_a=\omega_a'$ for any other $a \neq i,j$. The parity condition can be satisfied as $n>2$. 
\end{proof}

\begin{lemma}\label{lem:wt_automorphism_orthogonal}
    Let $n\geq 3$ and define the automorphism group of $\Xi_n^+$
    \begin{align*}
        \Omega_n^+:=\{A \in \GL_n(\R): A(\Xi_n^+)=\Xi_n^+\}.
    \end{align*}
    Then $\Omega_n^+$ is orthogonal, i.e., $\Omega_n^+ \subset O_n(\R)$, and it preserves $\Phi_n$.
\end{lemma}

\begin{proof}
    By Lemma~\ref{lem:second_moment_of_weights}(a), for any element $A \in \Omega_n^+$, we have
    \begin{align*}
        2^{n-3}I_n=\sum_{\omega \in \Xi_n^+}(A\omega)(A\omega)^t=A \bigl(\sum_{\omega \in \Xi_n^+} \omega\omega^t\bigl) A^t = 2^{n-3}AA^t. 
    \end{align*}
    This implies $AA^t=I_n$. As $\Omega_n^+$ is orthogonal, it preserves norms, so the second assertion follows from Lemma~\ref{lem:second_moment_of_weights}(b).
\end{proof}

\begin{lemma}\label{lem:Phi(G^der)_in_Phi_n}
    Let $\bbG \subset \GL_V$ be a connected reductive group as in Proposition~\ref{prop:classification}. Then $\Phi(\bbG^{\der}) \subset \Phi_n$.
\end{lemma}

\begin{proof}
    Let $\alpha \in \Phi(\bbG^{\der})$ be an arbitrary root. The reflection $s_{\alpha}$ with respect to $\alpha$ is a linear map on the weight space that preserves $\Xi_n^+$, so by Lemma~\ref{lem:wt_automorphism_orthogonal}, it preserves $\Phi_n$. The automorphism group of $\Phi_n$ is the signed permutation group $(\Z/2\Z)^n \rtimes S_n$, which is isomorphic to the Weyl group $W_{B_n}$ of type $B_n$. By \cite[Proposition~2.5(ii)]{HL26}, $s_{\alpha}$ is the reflection with respect to a root of $B_n$, so $\alpha \in \R e_i$ or $\alpha \in \R (e_i \pm e_j)$ for $1\leq i \neq j \leq n$. A single coordinate sign change does not preserve $\Xi_n^+$, so $\alpha=c(e_i \pm e_j)$ for some $c \in \R$.

    On the other hand, as $\mathfrak g^{\ss}:=\Lie(\bbG^{\der}) \hookrightarrow \End(V) \simeq V \otimes V^{\vee}$, the root $\alpha$ belongs to $\Diff(\Xi_n^+)$, the weight multiset of $V\otimes V^{\vee}$. Hence $c$ must be $\pm 1$.
\end{proof}

\begin{proof}[Proof of Proposition~\ref{prop:classification}]
    We consider a graph whose vertices are $\{1,2,\ldots,n\}$, and whose edges are the pairs $(i,j)$ for which there exists a root $\alpha \in \Phi(\bbG^{\der})$ of the form $\alpha=\epsilon_i e_i+\epsilon_j e_j$. As we have shown in the proof of Lemma~\ref{lem:Phi(G^der)_in_Phi_n}, any $\alpha$ must be of such form. Let $I_a$ for $a=1,\ldots,r$ be all connected components of this graph. We abbreviate notation so that $I_a$ also denotes its set of vertices. Clearly, $|I_a|\geq 2$ and $\Phi(\bbG^{\der}) \subset \coprod_a \Phi_D(I_a)$.

    To show $\Phi_D(I_a) \subset \Phi(\bbG^{\der})$, choose a spanning tree of each $I_a$, say $T_a$. Replacing $e_k$ by $-e_k$ if necessary, we may assume that $e_i-e_j \in \Phi(\bbG^{\der})$ for every edge $(i,j)$ of $T_a$. For distinct $i,j \in I_a$, choose a path from $i$ to $j$, say $\{i,i_1,\ldots,i_k=j\}$. Since $e_i-e_{i_1}, e_{i_1}-e_{i_2} \in \Phi(\bbG^{\der})$, we have 
    \begin{align*}
        s_{e_{i_1}-e_{i_2}}(e_i-e_{i_1})=e_i-e_{i_2} \in \Phi(\bbG^{\der}).
    \end{align*}
    Consequently,
    \begin{align*}
        s_{e_{i_2}-e_{i_3}}(e_i-e_{i_2})=e_i-e_{i_3} \in \Phi(\bbG^{\der}).
    \end{align*}
    Repeating this process, we obtain $e_i-e_j \in \Phi(\bbG^{\der})$. Now it suffices to show that at least one root of the form $e_i + e_j$ with $i,j \in I_a$ belongs to $\Phi(\bbG^{\der})$. Indeed, since $s_{e_i+e_j}(e_i-e_k)=-e_j-e_k$, we may apply a similar argument as above. Suppose not for contradiction. If we write $\alpha=\sum_{i=1}^n c_i e_i$, then one has
    \begin{align*}
        \sum_{i \in I_a} c_i =0,
    \end{align*}
    which implies that the rank of $\bbG^{\der}$ is smaller than $n$. Therefore, $\Phi_D(I_a) \subset \Phi(\bbG^{\der})$ for every $1 \leq a \leq r$. Consequently, $\bbG$ is of type $D_{|I_1|} \times \cdots \times D_{|I_r|}$.

    The simply connected cover is now given by
    \begin{align*}
        \bbG^{\rm sc} \simeq \Spin_{2|I_1|} \times \cdots \times \Spin_{2|I_r|} \longrightarrow \bbG^{\der}.
    \end{align*}
    One can easily verify that $(D_{|I_1|} \times \cdots \times D_{|I_r|}, \spin^{\eta_1}\boxtimes \cdots \boxtimes \spin^{\eta_r})$ has the weights \eqref{eqn:wts_of_tensor_of_spins} and their union as multisets equals $\Xi_n^+$. Therefore, as a $\bbG^{\rm sc}$-representation, $V$ is isomorphic to the representation \eqref{eqn:direct_sum_of_tensor_of_spins}.
\end{proof}

\medskip

\section{Potential automorphy of regular subrepresentations}\label{sec:potential_automorphy}

We record the following potential automorphy result for certain three-dimensional regular subrepresentations which is particularly useful in studying $\lambda$-independence. We say that a $d$-dimensional representation $\sigma_\lambda$ of $\Gal_K$ is {\it potentially regular cuspidal automorphic} over a totally real extension of $K$ if there exists a finite Galois totally real extension $K'/K$ such that $\sigma_{\lambda}|_{\Gal_{K'}}$ is attached to a regular algebraic polarized cuspidal automorphic representation of $\GL_d(\mathbb A_{K'})$.

\begin{prop}{\cite[Proposition 2.12(b)]{Hui23b}}\label{prop:SO3_potential_automorphy}
    Let $K$ be a totally real field and 
		$$\{R_{\lambda}:\mathrm{Gal}_{K} \to \mathrm{GL}_d(E_{\lambda})\}_{\lambda}$$ 
		be a semisimple $E$-rational strictly compatible system. There is a finite set of primes $S_R \subset \Sigma_E$ such that the following holds:
		for $\lambda_1\notin S_R$, if $\sigma_{\lambda_1}$ is a regular three-dimensional subrepresentation of $R_{\lambda_1} \otimes \overline{E}_{\lambda_1}$ such that the derived subgroup $\bbG_{\sigma_{\lambda_1}}^{\mathrm{der}}$ of its algebraic monodromy group is $\mathrm{SO}_3$ (as a group embedded in $\mathrm{GL_3}$), then $\sigma_{\lambda_1}$ is potentially regular cuspidal automorphic over a totally real extension of $K$. Moreover, such a subrepresentation $\sigma_{\lambda_1}$ is part of a strictly compatible system of $K$.
\end{prop}

We obtain the following analogue in arbitrary dimension.

\begin{prop}\label{prop:SO_potential_automorphy}
    Let $K$ be a totally real field and
	$$\{R_{\lambda}:\mathrm{Gal}_{K} \to \mathrm{GL}_d(\overline E_{\lambda})\}_{\lambda}$$ 
	be a semisimple $E$-rational strictly compatible system. 
    \begin{enumerate}
        \item[\normalfont(a)] There is a Dirichlet density one set of rational primes $\mathcal L_R$ such that the following holds: for $\lambda_1 \mid \ell_1$, $\ell_1 \in \mathcal L_R$, if $\sigma_{\lambda_1}: \Gal_{K} \longrightarrow \GL(W_{\lambda_1})$ is a regular irreducible subrepresentation of $R_{\lambda_1}$ such that $\bbG_{\sigma_{\lambda_1}}$ is connected, semisimple, and contained in $O(W_{\lambda_1},B_{\lambda_1})$ for some nondegenerate symmetric bilinear form $B_{\lambda_1}$ on $W_{\lambda_1}$, then it is potentially regular cuspidal automorphic over a totally real extension of $K$. Such a subrepresentation $\sigma_{\lambda_1}$ is part of a strictly compatible system of $K$.
        \item[\normalfont(b)] There is a finite set of primes $S_R \subset \Sigma_E$ such that the following holds: for $\lambda_1 \notin S_R$, if $\sigma_{\lambda_1}: \Gal_{K} \longrightarrow \GL(W_{\lambda_1})$ is a regular irreducible subrepresentation of $R_{\lambda_1}$ such that $\bbG_{\sigma_{\lambda_1}}$ is connected, semisimple, contained in $O(W_{\lambda_1},B_{\lambda_1})$, and of type $A$, then the same conclusion holds as in (a).
    \end{enumerate}
\end{prop}

\begin{proof}
    (a) According to \cite[Theorem~1.4]{BH26}, we may choose a Dirichlet density one set $\mathcal L_R$ of rational primes such that if $\lambda_1 \mid \ell_1$ and $\ell_1 \in \mathcal L_R$, then any irreducible constituent of $R_{\lambda_1}$ and $\End(R_{\lambda_1})$ is residually irreducible. Note that, by definition, $\End(\sigma_{\lambda_1})^{\bbG_{\sigma_{\lambda_1}}}$ is the space of $\bbG_{\sigma_{\lambda_1}}$-equivariant linear endomorphisms of $W_{\lambda_1}$, so by Schur's lemma, we have
    \begin{align*}
        \End(\sigma_{\lambda_1})^{\bbG_{\sigma_{\lambda_1}}}=\mathbf 1.
    \end{align*}
    On the other hand, if we let $U$ be a $1$-dimensional subrepresentation of $\End(\sigma_{\lambda_1})$, then we have an algebraic character
    \begin{align*}
        \chi: \bbG_{\sigma_{\lambda_1}} \longrightarrow \GL(U) \simeq \mathbb G_m.
    \end{align*}
    As $\mathbb G_m$ is abelian, $\bbG_{\sigma_{\lambda_1}}^{\der} \subseteq \ker \chi$. Since $\bbG_{\sigma_{\lambda_1}}$ is connected and semisimple, we have $\bbG_{\sigma_{\lambda_1}}=\bbG_{\sigma_{\lambda_1}}^{\der}$ and hence $\chi$ must be the trivial representation. In short,
    \begin{align*}
        \End(\sigma_{\lambda_1}) \simeq \mathbf 1 \oplus \bigoplus_j U_j
    \end{align*}
    for some irreducible representations $U_j$ with $\dim(U_j) \geq 2$. The semisimplified reduction gives the irreducible decomposition
    \begin{align}\label{eqn:End(sigma_red)_decomposition}
        \overline{\End(\sigma_{\lambda_1})}=\End(\overline \sigma_{\lambda_1})^{\ss} \simeq \mathbf 1 \oplus \bigoplus_j \overline U_j.
    \end{align}
    By \cite[Theorem~1.4(i)]{BH26}, each  $\overline U_j$ is irreducible of dimension $\geq 2$.

    We will use \cite[Theorem~C]{BLGGT14} to prove potential automorphy. It follows immediately from the assumptions that $\sigma_{\lambda_1}$ is unramified at all but finitely many primes, and the algebraic monodromy group is contained in ${\rm GO}(W_{\lambda_1},B_{\lambda_1})$ with the totally even multiplier. We may exclude finitely many primes from $\mathcal L_R$ so that the following hold: if $\ell_1 \in \mathcal L_R$, then $\ell_1$ is unramified in $K$, $\ell_1 \geq 2(\dim W_{\lambda_1}+1)$, $\sigma_{\lambda_1}|_{\Gal_{K_{v_1}}}$ for arbitrary $v_1 \mid \ell_1$ is crystalline, and $\HT_{\tau}(\sigma_{\lambda_1}) \subset~[a,a+\ell_1-2]$ for some $a \in \Z$. These imply potential diagonalizability of $\sigma_{\lambda_1}$ at $\ell_1$ by \cite[Lemma~1.4.3]{BLGGT14}. Lastly, suppose for contradiction that $\overline \sigma_{\lambda_1}|_{\Gal_{K(\zeta_{\ell_1})}}$ is reducible. Since any irreducible constituent of $R_{\lambda_1}$ is residually irreducible, $\overline \sigma_{\lambda_1}$ is irreducible. By Clifford's theorem (cf. \cite[Theorem~5.3.1]{Web16}), $\overline \sigma_{\lambda_1}|_{\Gal_{K(\zeta_{\ell_1})}}$ is semisimple, so we may write $\overline \sigma_{\lambda_1}|_{\Gal_{K(\zeta_{\ell_1})}}=\sigma' \oplus \sigma''$ for two nonzero subrepresentations $\sigma', \sigma''$ of $\overline \sigma_{\lambda_1}|_{\Gal_{K(\zeta_{\ell_1})}}$. Note that the two projection maps onto $\sigma', \sigma''$ are $\Gal_{K(\zeta_{\ell_1})}$-equivariant, so we have
    \begin{align*}
        \dim \End(\overline \sigma_{\lambda_1})^{\Gal_{K(\zeta_{\ell_1})}} \geq 2.
    \end{align*}
    As $\Gal_{K(\zeta_{\ell_1})}$ is a normal subgroup of $\Gal_{K}$, $\End(\overline \sigma_{\lambda_1})^{\Gal_{K(\zeta_{\ell_1})}}$ is $\Gal_{K}$-stable, so it can be seen as a $\Gal(K(\zeta_{\ell_1})/K)$-representation. Since $\Gal(K(\zeta_{\ell_1})/K)$ is a subgroup of a cyclic group of order coprime to~$\ell_1$, $\End(\overline \sigma_{\lambda_1})^{\Gal_{K(\zeta_{\ell_1})}}$ is a semisimple $\Gal(K(\zeta_{\ell_1})/K)$-representation, and each irreducible constituent of $\End(\overline \sigma_{\lambda_1})^{\Gal_{K(\zeta_{\ell_1})}}$ is one-dimensional, so there are at least $2$ one-dimensional constituents of $\End(\overline \sigma_{\lambda_1})^{\Gal_{K(\zeta_{\ell_1})}} \leq \End(\overline \sigma_{\lambda_1})$. This contradicts~\eqref{eqn:End(sigma_red)_decomposition}. Therefore, all the conditions in \cite[Theorem~C]{BLGGT14} are satisfied.

    (b) In addition to the argument above, it is enough to show that when $\sigma_{\lambda_1}$ is of type $A$, $\overline \sigma_{\lambda_1}|_{\Gal_{K(\zeta_{\ell_1})}}$ is irreducible for all but finitely many $\lambda_1$. This follows from a combination of \cite[Theorem~1.3]{BH26} and \cite[Theorem~2.10(iv), Proposition~2.11]{Hui23b}. 
\end{proof}

\medskip

\section{Exclusion of simple factors}\label{sec:exclusion_of_simple_factors}

\begin{lemma}\label{lem:rank_0_or_n}
    Let $K$ be a number field and $\{R_{\lambda}: \Gal_{K} \longrightarrow \GL_d(\overline E_{\lambda})\}_{\lambda \in \Sigma_E}$ be a semisimple $E$-rational compatible system. Suppose that for some prime $\lambda_1$, there is an algebraic representation $$r_{\lambda_1}:\bbG_{R_{\lambda_1}} \longrightarrow \GL(W_{\lambda_1})$$ over $\overline E_{\lambda_1}$ such that a representation $\sigma_{\lambda_1}:=r_{\lambda_1}\circ R_{\lambda_1}$ belongs to a semisimple $E$-rational compatible system $\{\sigma_{\lambda}: \Gal_{K} \longrightarrow \GL(W_{\lambda})\}_{\lambda \in \Sigma_E}$.
    Then we have the following.
    \begin{enumerate}
        \item[\normalfont(a)] There is a family of algebraic representations $\{r_{\lambda}:\bbG_{R_{\lambda}} \longrightarrow \GL(W_{\lambda})\}_{\lambda \in \Sigma_E}$ containing $r_{\lambda_1}$ such that $\sigma_{\lambda}=r_{\lambda} \circ R_{\lambda}$ for every $\lambda$. Under the identification between the formal characters $\bbT_{R_{\lambda_1}}^{\der} \simeq \bbT_{R_{\lambda_2}}^{\der}$ (and hence $X^*(\bbT_{R_{\lambda_1}}^{\der}) \simeq X^*(\bbT_{R_{\lambda_2}}^{\der})$), the formal characters of $r_{\lambda_1}(\bbG_{R_{\lambda_1}}^{\der})$ and $r_{\lambda_2}(\bbG_{R_{\lambda_2}}^{\der})$ coincide.
        \item[\normalfont(b)] If we further assume that the derived part of the algebraic monodromy group $\bbG_{R_{\lambda_0}}^{\der}$ is almost simple of rank $n$, then the derived algebraic monodromy group $\bbG_{\sigma_{\lambda}}^{\der}$ has rank $0$ or $n$.
    \end{enumerate}
    
\end{lemma}

\begin{proof}
    (a) Consider a semisimple $E$-rational compatible system $\{R_{\lambda} \oplus \sigma_{\lambda}\}_{\lambda}$. Let $\widehat \bbG_{\lambda}\subset \bbG_{R_{\lambda}} \oplus \bbG_{\sigma_{\lambda}}$ be the algebraic monodromy group of $R_{\lambda} \oplus \sigma_{\lambda}$. Denote by
    \begin{align*}
        \pi_{1,\lambda}&: \widehat \bbG_{\lambda} \longrightarrow \bbG_{R_{\lambda}}, \\
        \pi_{2,\lambda}&: \widehat \bbG_{\lambda} \longrightarrow \bbG_{\sigma_{\lambda}}
    \end{align*}
    the projection maps. 
    By construction, $\pi_{1,\lambda_1}$ is an isomorphism between two algebraic groups. According to \cite[Corollary~3.13]{HL26}, $\pi_{1,\lambda}$ is an isomorphism for every~$\lambda$. Put $r_{\lambda}:=\pi_{2,\lambda} \circ \pi_{1,\lambda}^{-1}$. Then we have $\sigma_{\lambda}=r_{\lambda} \circ R_{\lambda}$, in particular, $\sigma_{\lambda_0}=r_{\lambda_0} \circ R_{\lambda_0}$. We complete the proof by applying \cite[Theorem~3.12(ii)]{HL26} to $\{R_{\lambda} \oplus \sigma_{\lambda}\}_{\lambda}$. 
    
    (b) Note that $\bbG_{\sigma_{\lambda_0}}^{\der}=r_{\lambda_0}(\bbG_{R_{\lambda_0}}^{\der})$ has rank $0$ or $n$. The assertion immediately follows from Theorem~\ref{thm_formal bi-char indep}(c).
\end{proof}

\begin{prop}\label{prop:simple_factor_A_1_cannot_happen}
    Let $K$ be a totally real field and $\{\rho_{\lambda}:\Gal_{K} \longrightarrow \GL_d(\overline E_{\lambda})\}_{\lambda}$ be a regular connected semisimple $E$-rational strictly compatible system. Suppose $\bbG_{\rho_{\lambda_0}}^{\der}$ is almost simple of rank $n > 1$ for some prime $\lambda_0$. Then, for all but finitely many $\lambda$, $\mathfrak g_{\lambda}^{\der}:=\Lie(\bbG_{\rho_\lambda}^{\der})$ has no simple factor of type $A_1$.
\end{prop}

\begin{proof}
    According to \cite[Theorem~1.3]{BH26}, by extending $E$, we may assume each $\rho_{\lambda}$ is defined over $E_{\lambda}$. Fix any prime $\lambda_1 \notin S_{R}$, where $S_{R}$ is a finite set of primes as in Proposition~\ref{prop:SO3_potential_automorphy} with $R_{\lambda}=\End(\rho_{\lambda})$. Suppose for contradiction that $\mathfrak g_{\lambda_1}^{\der}$ has a simple factor isomorphic to $\mathfrak{sl}_2$. We consider the adjoint action of $\bbG_{\rho_{\lambda_1}}$ on $\mathfrak g_{\lambda_1}^{\der}$. Since $\bbG_{\rho_{\lambda_1}}$ is connected, the adjoint action preserves each simple factor (cf. \cite[Proposition~8.2(d)]{Hum75}), so we have a $3$-dimensional subrepresentation of this adjoint representation acting on $\mathfrak{sl}_2$. We denote its associated Galois representation by $\sigma_{\lambda_1}:=\Ad|_{\mathfrak{sl}_2}(\rho_{\lambda_1})$,
    \begin{align*}
        \sigma_{\lambda_1}:\Gal_{K}
        \xrightarrow{\rho_{\lambda_1}}
        \mathbf G_{\rho_{\lambda_1}}
        \xrightarrow{\Ad|_{\mathfrak{sl}_2}}
        \GL(\mathfrak{sl}_2).
    \end{align*}
    Then $\mathfrak{sl}_2 \leq \mathfrak g_{\lambda_1}^{\der} \leq \End(V_{\lambda_1})$, i.e., $\sigma_{\lambda_1}$ is a subrepresentation of $\End(\rho_{\lambda_1})$, and the algebraic monodromy group $\bbG_{\sigma_{\lambda_1}}$ is $\SO_3$. By~\eqref{eqn:HT_of_r_circ_rho_lambda}, the $\tau$-Hodge--Tate weights of $\sigma_{\lambda_1}$ are given by
    \begin{align*}
        \HT_{\tau}(\sigma_{\lambda_1})=\{-\langle \alpha,\mu_{\HT_{\tau}}(\rho_{\lambda_1})\rangle, 0, \langle \alpha,\mu_{\HT_{\tau}}(\rho_{\lambda_1})\rangle\},
    \end{align*}
    where $\alpha \in \Phi(A_1)$ is a root of a simple factor $\mathfrak{sl}_2$.
    As $\alpha=\omega-\omega' \in \Diff(\Xi(\rho_{\lambda_1}))$ and $\langle \omega,\mu_{\HT_{\tau}}(\rho_{\lambda_1})\rangle \neq \langle \omega',\mu_{\HT_{\tau}}(\rho_{\lambda_1})\rangle$ by regularity of $\rho_{\lambda_1}$, we have $\langle \alpha,\mu_{\HT_{\tau}}(\rho_{\lambda_1})\rangle \neq 0$, so $\sigma_{\lambda_1}$ is also regular. After extending the coefficient field if necessary, we deduce from
    Proposition~\ref{prop:SO3_potential_automorphy} applied to $R_{\lambda}=\End(\rho_{\lambda})$ that $\sigma_{\lambda_1}$ is part of a strictly compatible system. By Lemma~\ref{lem:rank_0_or_n}, we conclude that $\bbG_{\sigma_{\lambda_1}}^{\der}$ has either rank $0$ or $n\geq 2$, which yields a contradiction.
\end{proof}

The adjoint representation $\sigma_{\lambda}$ on $\mathfrak{sl}_2$ appearing in the proof of Proposition~\ref{prop:simple_factor_A_1_cannot_happen} can be understood in two different ways as follows. If the derived algebraic monodromy group of $\rho_{\lambda}$ has a simple factor of type $A_1$, then via the adjoint quotient $\bbG_{\lambda}^{\ad}=\bbG_{\lambda}/Z(\bbG_{\lambda}) = \Ad(\bbG_{\lambda})$, we have a Galois representation $\sigma_{\lambda}$ given by
\begin{align*}
    \bbG_{\lambda} \longrightarrow \bbG_{\lambda}^{\ad} \longrightarrow \PGL_2 \xrightarrow{\Ad} \GL(\mathfrak{sl}_2).
\end{align*}
Equivalently, it can be written as
\begin{align*}
    \bbG_{\lambda} \longrightarrow \bbG_{\lambda}^{\ad} \longrightarrow \SO_3 \xrightarrow{\Std} \GL_3.
\end{align*}
The former realization is not suitable for extending our argument to the higher rank case, that is, when $\bbG_{\lambda}^{\der}$ has a simple factor of type $A_m$. Even if $\rho_{\lambda}$ is regular, the deduced representation $\sigma_{\lambda}$ is not regular in general. On the other hand, the latter form can naturally be generalized to the situation when $\bbG_{\lambda}^{\der}$ has a simple factor of type $B_m$. Using this, we can extend Proposition~\ref{prop:simple_factor_A_1_cannot_happen} to exclude simple factors of type $B_m$ for $\lambda$ lying over a Dirichlet density one set of rational primes as follows.

\begin{prop}\label{prop:simple_factor_B_m_cannat_happen}
    Let $K$ be a totally real field and $\{\rho_{\lambda}:\Gal_{K} \longrightarrow \GL_d(\overline E_{\lambda})\}_{\lambda}$ be a regular connected semisimple $E$-rational strictly compatible system. Suppose $\bbG_{\rho_{\lambda_0}}^{\der}$ is almost simple of rank $n$ for some prime $\lambda_0$. There is a Dirichlet density one set of rational primes $\mathcal L$ such that if $\lambda \mid \ell$ and $\ell \in \mathcal L$, then $\mathfrak g_{\lambda}^{\der}:=\Lie(\bbG_{\rho_\lambda}^{\der})$ has no simple factor of type $B_m$ with $m<n$.
\end{prop}

\begin{proof}
    Note that the adjoint representation $\Ad: \SO_{2m+1} \longrightarrow \GL(\mathfrak{so}_{2m+1})$ is faithful and self-dual. By Lemma~\ref{lem:faithful_self-dual_repn_tensor}, for each $m$ with $1 \leq m <n$, there exists a non-negative integer $N_m$ such that the standard representation $\Std: \SO_{2m+1} \longrightarrow \GL_{2m+1}$ is a subrepresentation of $\Ad^{\otimes N_m}$. Choose $\mathcal L=\mathcal L_{R}$ as in Proposition~\ref{prop:SO_potential_automorphy}(a) with $R_{\lambda}=\bigoplus_{m=1}^{n-1} \End(\rho_{\lambda})^{\otimes N_m}$. For $\lambda_1 \mid \ell_1$ and $\ell_1 \in \mathcal L$, assume for contradiction that $\bbG_{\lambda_1}^{\der}$ has a simple factor of type $B_m$. Then we have a canonical projection $\bbG_{\rho_{\lambda_1}} \longrightarrow \bbG_{\rho_{\lambda_1}}^{\ad} \longrightarrow \SO_{2m+1}$. Define $\sigma_{\lambda_1}$ by
    \begin{align*}
        \sigma_{\lambda_1}: \Gal_{K} \xrightarrow{\rho_{\lambda_1}} \bbG_{\rho_{\lambda_1}} \xrightarrow{\rm proj} \SO_{2m+1} \xrightarrow{\Std} \GL_{2m+1},
    \end{align*}
    that is, $\sigma_{\lambda_1}:=\Std \circ {\rm proj} \circ \rho_{\lambda_1}$. Similarly, define $\psi_{\lambda_1}:=\Ad \circ {\rm proj} \circ \rho_{\lambda_1}$,
    \begin{align*}
        \psi_{\lambda_1}: \Gal_{K} \xrightarrow{\rho_{\lambda_1}} \bbG_{\rho_{\lambda_1}} \xrightarrow{\rm proj} \SO_{2m+1} \xrightarrow{\Ad} \GL(\mathfrak{so}_{2m+1}).
    \end{align*}
    Clearly, we have $\bbG_{\sigma_{\lambda_1}}=\SO_{2m+1}$, which satisfies the conditions on the algebraic monodromy group in Proposition~\ref{prop:SO_potential_automorphy}(a). We also have $\sigma_{\lambda_1} \leq \psi_{\lambda_1}^{\otimes N_m} \leq \Ad^0(\rho_{\lambda_1})^{\otimes N_m} \leq \End(\rho_{\lambda_1})^{\otimes N_m}$, so $\sigma_{\lambda_1}$ is a subrepresentation of $R_{\lambda_1}$.
    Note that the root system and the formal character of $\sigma_{\lambda_1}$ are given by
    \begin{align*}
        \Phi(B_m)&=\{\pm e_i: 1\leq i\leq m\} \cup \{\pm e_i \pm e_j: 1\leq i<j \leq m\}, \\
        \Xi(\sigma_{\lambda_1})&=\{0, \pm e_i: 1\leq i\leq m\}.
    \end{align*}
    Thus by~\eqref{eqn:HT_of_r_circ_rho_lambda}, the $\tau$-Hodge--Tate weights are
    \begin{align*}
        \HT_{\tau}(\sigma_{\lambda_1})=\{0, \pm \langle e_i, \mu_{\HT_{\tau}}(\rho_{\lambda_1}) \rangle: 1\leq i \leq m\}.
    \end{align*}
    Since $\rho_{\lambda_1}$ is regular and
    $\Phi(B_m) \subset \Diff(\Xi(\rho_{\lambda_1}))$,
    we have $\langle \alpha,\mu_{\HT_{\tau}}(\rho_{\lambda_1})\rangle \neq 0$ for every $\alpha \in~\Phi(B_m)$.
    In particular, $\langle e_i,\mu_{\HT_{\tau}}(\rho_{\lambda_1})\rangle \neq 0$ and $\langle e_i, \mu_{\HT_{\tau}}(\rho_{\lambda_1}) \rangle \neq \pm \langle e_j, \mu_{\HT_{\tau}}(\rho_{\lambda_1}) \rangle$ for every $i \neq j$. Proposition~\ref{prop:SO_potential_automorphy}(a) implies that $\sigma_{\lambda_1}$ is part of a strictly compatible system of~$K$. By Lemma~\ref{lem:rank_0_or_n}, we conclude that $\bbG_{\sigma_{\lambda_1}}^{\der}$ has either rank $0$ or $n$, which yields a contradiction.
\end{proof}

The argument in the proof of Proposition~\ref{prop:simple_factor_B_m_cannat_happen} cannot be used directly to exclude a simple factor of type $D_m$. In contrast to the case of type $B_m$, the adjoint representation of $\SO_{2m}$ on $\mathfrak{so}_{2m}$ is not faithful. In fact, the standard representation of $\SO_{2m}$ does not
occur in a tensor power of the adjoint representation. However, if we further assume that $\{\rho_{\lambda}\}_{\lambda}$ is rectangular and $\bbG_{\rho_{\lambda_0}}^{\der}$ acts irreducibly, we can also exclude a proper simple factor of type~$D_m$ as follows.

\begin{prop}\label{prop:simple_factor_D_m_cannat_happen_rectangular}
    Let $K$ be a totally real field and $\{\rho_{\lambda}:\Gal_{K} \longrightarrow \GL_d(\overline E_{\lambda})\}_{\lambda}$ be a regular connected rectangular semisimple $E$-rational strictly compatible system. Suppose $\bbG_{\rho_{\lambda_0}}^{\der}$ is almost simple of rank $n$ and $Z(\bbG_{\rho_{\lambda_0}})^{\circ}$ acts by scalars for some prime $\lambda_0$. There is a Dirichlet density one set of rational primes $\mathcal L$ such that if $\lambda \mid \ell$ and $\ell \in \mathcal L$, then $\mathfrak g_{\lambda}^{\der}:=\Lie(\bbG_{\rho_\lambda}^{\der})$ has no simple factor of type $D_m$ with $m<n$.
\end{prop}

\begin{proof}
    Choose $\mathcal L=\mathcal L_R$ as in Proposition~\ref{prop:SO_potential_automorphy}(a) with $R_{\lambda}=\End(\rho_{\lambda})$. For $\lambda_1 \mid \ell_1$ and $\ell_1 \in \mathcal L$, assume for contradiction that $\bbG_{\rho_{\lambda_1}}^{\der}$ has a simple factor of type $D_m$. Denote the underlying space of $\rho_{\lambda_1}$ by $V$. According to \cite[Theorem~1.1]{HL26}, we may write $V=U \otimes U'$, where $U$ is the spin representation of type $D_m$ and $U'$ is a rectangular representation of the remaining factor (when $m=4$, we may assume that $U$ is the spin representation after applying an outer automorphism of $\Spin_8$). In other words, if we write the simply connected cover of $\bbG_{\rho_{\lambda_1}}^{\der}$ as 
    \begin{align*}
        \pi: \bbG_{\rho_{\lambda_1}}^{\rm sc}=\Spin_{2m} \times \mathbf H \longrightarrow \bbG_{\rho_{\lambda_1}}^{\der},
    \end{align*} 
    then $\pi(g,h)(u\otimes u')=\spin(g)u \otimes \psi(h)u'$ for some rectangular representation $\psi$ of $\mathbf H$. 

    One can verify that, by comparing formal characters, $(D_m,\End(\spin))$ is isomorphic to $(D_m,\bigoplus_{k=0}^{2m} (\wedge^k \Std))$. In particular, $\Std$ is a subrepresentation of $\End(\spin)$, so we can find a $\Spin_{2m}$-subrepresentation $W$ of $\End(U)$ of type $(D_m,\Std)$. Via the embedding $W \hookrightarrow W \otimes \{{\rm id}_{U'}\}$, we may regard $W$ as a $\bbG_{\rho_{\lambda_1}}^{\der}$-subrepresentation of $\End(V) \simeq \End(U) \otimes \End(U')$. By Theorem~\ref{thm_formal bi-char indep}, $Z(\bbG_{\rho_{\lambda_1}})^{\circ}$ also acts by scalars, so it acts on $\End(V)$ trivially. Therefore, $W$ is a $\bbG_{\rho_{\lambda_1}}$-subrepresentation of $\End(V)$.

    Now we define a Galois representation $\sigma_{\lambda_1}$ by
    \begin{align*}
        \Gal_{K} \xrightarrow{\rho_{\lambda_1}} \bbG_{\rho_{\lambda_1}} \longrightarrow \GL(W).
    \end{align*}
    By definition, $\bbG_{\sigma_{\lambda_1}} = \SO_{2m}$. To prove that $\sigma_{\lambda_1}$ is regular, note that the $\tau$-Hodge--Tate weights of a rectangular representation $\rho_{\lambda_1}$ are given by
    \begin{align*}
        &\HT_{\tau}(\rho_{\lambda_1}) \\
        &=\bigg\{\langle \omega_Z, \mu_{\HT_{\tau}}(\rho_{\lambda_1})\rangle + \sum_{i=1}^m \frac{1}{2}\epsilon_i \langle e_i, \mu_{\HT_{\tau}}(\rho_{\lambda_1})\rangle + \langle\omega, \mu_{\HT_{\tau}}(\rho_{\lambda_1})\rangle: \ \epsilon_i \in \{\pm 1\},\ \omega \in \Xi(U')\bigg\}, 
    \end{align*}
    where $\omega_Z$ is the unique weight of $V$ as a $Z(\bbG_{\rho_{\lambda_1}})^{\circ}$-representation. On the other hand, by~\eqref{eqn:HT_of_r_circ_rho_lambda}, 
    \begin{align*}
        \HT_{\tau}(\sigma_{\lambda_1})=\{\pm \langle e_1, \mu_{\HT_{\tau}}(\rho_{\lambda_1})\rangle, \ldots, \pm \langle e_m, \mu_{\HT_{\tau}}(\rho_{\lambda_1})\rangle\}.
    \end{align*}
    Any element of $\HT_{\tau}(\sigma_{\lambda_1})$ is nonzero since $\HT_{\tau}(\rho_{\lambda_1})$ consists of distinct numbers. Also, $\langle e_i, \mu_{\HT_{\tau}}(\rho_{\lambda_1})\rangle \neq \pm \langle e_j, \mu_{\HT_{\tau}}(\rho_{\lambda_1})\rangle$ for any $i\neq j$ since $e_i \pm e_j \in \Phi(D_m) \subset \Diff(\Xi(\rho_{\lambda_1}))$. By Proposition~\ref{prop:SO_potential_automorphy}(a), $\sigma_{\lambda_1}$ belongs to a strictly compatible system of $K$. By Lemma~\ref{lem:rank_0_or_n}(b), we conclude that $\bbG_{\sigma_{\lambda_1}}^{\der}$ has either rank $0$ or $n$, which yields a contradiction.
\end{proof}

\medskip

\section{Proof of the main results}\label{sec:proof_of_main_results}

We first reduce the situation so that the given compatible system is connected.

\begin{lemma}\label{lem:connected_twist}
    Let $K$ be a number field and $\{\rho_{\lambda}: \Gal_K \longrightarrow \GL_N(\overline E_{\lambda})\}_{\lambda}$ be an $E$-rational semisimple compatible system of $K$. Suppose $\bbG_{\lambda_0}^{\der}$ acts irreducibly and every conjugation by an element in the normalizer $N_{\GL_N}(\bbG_{\lambda_0}^{\der})$ is an inner automorphism. Then we have the following. 
    \begin{enumerate}
        \item[\normalfont(a)] For some $m \in \{0,1\}$, a twisted compatible system $\{\rho_{\lambda}'=\rho_{\lambda}\otimes \varepsilon_{\ell,K}^m\}_{\lambda}$ is connected.
        \item[\normalfont(b)] If $\bbG_{\lambda_1,\C}^{\der}$ is $\GL_{N,\C}$-conjugate to $\bbG_{\lambda_0,\C}^{\der}$, then $\bbG_{\lambda_1,\C}$ is also $\GL_{N,\C}$-conjugate to $\bbG_{\lambda_0,\C}$.
    \end{enumerate}
\end{lemma}

\begin{proof}
    (a) At least one of $\det(\rho_{\lambda_0})$ and $\det(\rho_{\lambda_0}) \otimes \varepsilon_{\ell_0,K}^N$ has infinite image in $\overline E_{\lambda_0}^{\times}$; if not, then $\varepsilon_{\ell_0,K}^N$ has finite image, which cannot happen. Let $\rho_{\lambda}'=\rho_{\lambda} \otimes \varepsilon_{\ell,K}^m$, $m \in \{0,1\}$, be the corresponding twist of $\rho_{\lambda}$ so that the image of $\det(\rho_{\lambda_0}')=\det(\rho_{\lambda_0}) \otimes \varepsilon_{\ell_0,K}^{Nm}$ is infinite.

    To prove the assertion, note that $\bbG_{\lambda_0}^{\der} = (\bbG_{\lambda_0}')^{\der}=:\bbH$. On the other hand, we also have $\bbG_{\lambda_0}, \bbG_{\lambda_0}' \subseteq \mathbb G_m \bbH$. Indeed, any conjugation by $g \in N_{\GL_N}(\bbH)$ is an inner automorphism, i.e., there exists $h \in \bbH$ for which
    \begin{align*}
        gxg^{-1}=hxh^{-1}, \qquad \forall x \in \bbH.
    \end{align*}
    This is equivalent to saying that the linear map $h^{-1}g$ on the underlying space $V_{\lambda_0}$ is $\bbH$-equivariant. By Schur's lemma, $g=ah$ for some scalar $a \in \overline E_{\lambda_0}^{\times}$. Thus we have $$N_{\GL_N}(\bbH) \subseteq \mathbb G_m \bbH,$$ and consequently $\bbG_{\lambda_0}, \bbG_{\lambda_0}' \subseteq \mathbb G_m \bbH$. 

    From the relation $\bbH \subseteq \bbG_{\lambda_0}' \subseteq \mathbb G_m \bbH$, we have
    \begin{align*}
        \{1\} \subseteq \det(\bbG_{\lambda_0}')\subseteq \mathbb G_m.
    \end{align*}
    Since $\det(\bbG_{\lambda_0}')$ is not finite, we have $\det(\bbG_{\lambda_0}')=\mathbb G_m$. Now let $b \in \det(\bbG_{\lambda_0}')$ and choose $g \in \bbG_{\lambda_0}'$ such that $\det(g)=b$. We may write $g=ah$ for some $a \in \mathbb G_m$ and $h\in \bbH$ so that $aI=gh^{-1}~\in~\bbG_{\lambda_0}'$. As $a^N=\det(aI)=\det(g)=b$, we also have $bI \in \bbG_{\lambda_0}'$. This implies $\det(\bbG_{\lambda_0}')I = \mathbb G_m I \subseteq \bbG_{\lambda_0}'$, and consequently $\mathbb G_m \bbH \subseteq \bbG_{\lambda_0}'$. Therefore, $\bbG_{\lambda_0}'=~\mathbb G_m \bbH$ and hence it is connected. 

    (b) For brevity, we omit the notation $\C$ but any algebraic group here is considered over $\C$ after base change. As shown above, we have $\bbH \subseteq \bbG_{\lambda_0} \subseteq \mathbb G_m \bbH$, in particular $\bbH \subseteq \bbG_{\lambda_0}^{\circ} \subseteq \mathbb G_m \bbH$. As $\bbG_{\lambda_0}^{\circ}$ is an irreducible variety, it is either $\bbH$ or $\mathbb G_m \bbH$. If $\bbG_{\lambda_0}^{\circ}=\mathbb G_m \bbH$, then $\bbG_{\lambda_0}$ is connected, so the result follows from Theorem~\ref{thm_formal bi-char indep}(b),(c). Suppose $\bbG_{\lambda_0}^{\circ}=\bbH$. After conjugation, we have $\bbG_{\lambda_1}^{\der}=\bbH$, and hence $\bbG_{\lambda_1}^{\circ}=\bbH$. Let $c:=|\bbG_{\lambda}/\bbG_{\lambda}^{\circ}|$ be the order of the component group, which is independent of $\lambda$. From $\bbH \subseteq \bbG_{\lambda_0}, \bbG_{\lambda_1} \subseteq \mathbb G_m \bbH$, we obtain
    \begin{align*}
        \bbG_{\lambda_0}/\bbH, \bbG_{\lambda_1}/\bbH \leq \mathbb G_m \bbH/\bbH \simeq \mathbb G_m/(\mathbb G_m \cap \bbH).
    \end{align*}
    Since any $aI \in \mathbb G_m \cap \bbH$ satisfies $\det(aI)=a^N=1$, $\mathbb G_m \cap \bbH = \mu_z$ for some $z \in \mathbb N$, and hence $\mathbb G_m/(\mathbb G_m \cap \bbH) \simeq \mathbb G_m$. In particular, both $\bbG_{\lambda_0}/\bbH$ and  $\bbG_{\lambda_1}/\bbH$ are closed subgroups of $\mathbb G_m$ of order $c$, so we have
    \begin{align*}
        \bbG_{\lambda_0}/\bbH=\bbG_{\lambda_1}/\bbH=\mu_c.
    \end{align*}
    Therefore, both $\bbG_{\lambda_0}$ and $\bbG_{\lambda_1}$ are given by the same disjoint union of $c$ cosets of $\bbH$. 
\end{proof}

Now we complete the proofs of Theorems~\ref{thm:main_B_m}, \ref{thm:main_B_3}, and \ref{thm:main_D_5}. We may assume connectedness; consider $\rho_{\lambda}'=\rho_{\lambda}\otimes \varepsilon_{\ell,K}^m$ whose algebraic monodromy group is connected. Such a twist can be taken since any given derived algebraic monodromy group $\bbG_{\lambda_0}^{\der}$ in Theorem~\ref{thm:main_B_m}, \ref{thm:main_B_3}, and \ref{thm:main_D_5} satisfies the assumptions of Lemma~\ref{lem:connected_twist}; for $B_n$, $n \geq 3$, the outer automorphism group is trivial, and for $D_5$, the unique nontrivial outer automorphism exchanges two non-equivalent half-spin representations. Once we prove the assertion for $\{\rho_{\lambda}'\}_{\lambda}$, then the fact that $\bbG_{\lambda}^{\der} = (\bbG_{\lambda}')^{\der}$ and Lemma~\ref{lem:connected_twist}(b) complete the proof for $\{\rho_{\lambda}\}_{\lambda}$.

\begin{proof}[Proof of Theorem~\ref{thm:main_B_m}]
    By Theorem~\ref{thm_formal bi-char indep}, $\bbG_{\lambda}^{\der}$ acts as a length 2 hypercubic representation for any~$\lambda$. Combining Proposition~\ref{prop:simple_factor_A_1_cannot_happen} and the classification of rectangular representations \cite[Theorem~1.1]{HL26}, we see that for all but finitely many $\lambda$, either
    \begin{enumerate}
        \item[\normalfont(a)] $\rho_{\lambda}$ is of type $(B_n,\spin)$, or
        \item[\normalfont(b)] $\rho_{\lambda}$ is of type $(D_n,\spin)$, or
        \item[\normalfont(c)] $\bbG_{\lambda}^{\der}$ has a simple factor of type $B_m$ or $D_m$ with $m<n$.
    \end{enumerate}
    Let $\mathcal L$ be the intersection of two Dirichlet density one sets of rational primes in Proposition~\ref{prop:simple_factor_B_m_cannat_happen} and Proposition~\ref{prop:simple_factor_D_m_cannat_happen_rectangular}. If $\ell \in \mathcal L$ and $\lambda \mid \ell$, then $\bbG_{\lambda}^{\der}$ has no simple factor of type $B_m$ or $D_m$ with $m<n$. Suppose $\rho_{\lambda_1}$ is of type $(D_n,\spin)$ for some $\lambda_1 \mid \ell_1$ with $\ell_1 \in \mathcal L$. By the same argument as in the proof of Proposition~\ref{prop:simple_factor_D_m_cannat_happen_rectangular}, there exists a regular representation $\sigma_{\lambda_1}=r_{\lambda_1}\circ \rho_{\lambda_1} \leq \End(\rho_{\lambda_1})$ for some algebraic representation $r_{\lambda_1}:\bbG_{\lambda_1} \longrightarrow \GL(W)$ whose formal character is given by $\{\pm e_1,\ldots,\pm e_n\}$ (the condition $m<n$ in Proposition~\ref{prop:simple_factor_D_m_cannat_happen_rectangular} is needed only to apply Lemma~\ref{lem:rank_0_or_n}(b)). According to Proposition~\ref{prop:SO_potential_automorphy}(a) and Lemma~\ref{lem:rank_0_or_n}(a), $r_{\lambda_0}(\bbG_{\lambda_0}^{\der})$ has the same formal character under the identification of the formal characters of the spin representations at $\lambda_0$ and $\lambda_1$, so the weights of $r_{\lambda_0}$ are also given by $\{\pm e_1,\ldots,\pm e_n\}$. But here the root system of $\bbG_{\lambda_0}^{\der}$ is of type $B_n$. Thus $e_i - \alpha \in \Xi(r_{\lambda_0})$ for any $\alpha \in \Phi(B_n)$ with $\langle e_i, \alpha^{\vee}\rangle >0$, in particular $0 \in \Xi(r_{\lambda_0})$. This yields a contradiction.
\end{proof}

\begin{proof}[Proof of Theorem~\ref{thm:main_B_3}]
    By Theorem~\ref{thm_formal bi-char indep} and the classification of rectangular representations \cite[Theorem~1.1]{HL26}, $\bbG_{\lambda}$ is either of type $B_3$ or $A_1 \times B_2$ or $A_1 \times A_1 \times A_1$ or $D_3=A_3$. For all but finitely many $\lambda$, we may exclude type $A_1 \times B_2$ and $A_1 \times A_1 \times A_1$. Suppose that for some $\lambda_1 \mid \ell_1$ with $\ell_1 \gg 1$, $\bbG_{\lambda_1}$ is of type $D_3$ so that $\rho_{\lambda_1}$ is of type $(D_3,\spin)$. As in the proof of Theorem~\ref{thm:main_B_m} above, we may construct a regular representation $\sigma_{\lambda_1}=r_{\lambda_1}\circ \rho_{\lambda_1}$ whose algebraic monodromy group acts as the standard representation. Since $\bbG_{\lambda_1}$ is of type $A_3$, we apply Proposition~\ref{prop:SO_potential_automorphy}(b) and Lemma~\ref{lem:rank_0_or_n}(a). This yields a contradiction for the same reason as in the proof of Theorem~\ref{thm:main_B_m}.
\end{proof}

\begin{proof}[Proof of Theorem~\ref{thm:main_D_5}]
    Suppose that for some $\ell \gg 1$, $\rho_{\lambda}$ is not of type $(D_5, \spin^+)$. By Theorem~\ref{thm_formal bi-char indep} and Proposition~\ref{prop:classification}, $\bbG_{\lambda}$ must be of type $D_2 \times D_3$. Note that $D_2 = A_1 \times A_1$, so $\mathfrak g_{\lambda}^{\der}$ has a simple factor $A_1$. This contradicts Proposition~\ref{prop:simple_factor_A_1_cannot_happen}.
\end{proof}

\medskip

\section*{Acknowledgments}

The author would like to thank Boyi Dai for a discussion on half-spin representations at HKU Number Theory Days 2026, which provided the starting point for the present work, and for pointing out that the arguments for the main theorems extend to compatible systems over totally real fields.
The author has been supported by the National Research Foundation of Korea
(NRF) grant funded by the Korea government (MSIP) [No. RS-2024-00341327 and No. RS-2024-00415601
(G-BRL)].

\section*{AI disclosure}

% The author developed some mathematical arguments and worked out technical details with the help of AI tools. In particular, ChatGPT (Astra 6.3) suggested the statement of Corollary~\ref{cor:8-dim_automorphic_irreducibility}. It later turned out that the idea behind ChatGPT's proposed proof of this corollary could also be used to remove the connectedness assumption from the main results as stated in the previous version of this paper. The author then generalized the argument and formulated the result as Lemma~\ref{lem:connected_twist}. ChatGPT (Astra 6.3) also assisted to develop technical details in the proof of Proposition~\ref{prop:simple_factor_B_m_cannat_happen}, \ref{prop:simple_factor_D_m_cannat_happen_rectangular} in the guidance of the author. The naive strategy of the proof of Proposition~\ref{prop:classification} was originally suggested by ChatGPT (Astra 6.0), which was totally reconstructed and formalized by the author in the direction of showing the key idea. All mathematical arguments suggested by the AI were independently verified by the author, and the manuscript was written entirely by the author. ChatGPT was also used for proofreading. The author takes full responsibility for the mathematical content of this paper.

The author developed some mathematical arguments and worked out technical details with the help of AI tools. In particular, ChatGPT (Astra 6.3) suggested the statement of Corollary~\ref{cor:8-dim_automorphic_irreducibility}. It later turned out that the idea behind ChatGPT's proposed proof of this corollary could also be used to remove the connectedness assumption from the main results as stated in the previous version of this paper. The author then generalized the argument and formulated the result as Lemma~\ref{lem:connected_twist}. All mathematical arguments suggested by the AI were independently verified by the author, and the manuscript was written entirely by the author. ChatGPT was also used for proofreading. The author takes full responsibility for the mathematical content of this paper.


\begin{thebibliography}{}

\bibitem[BLGGT14]{BLGGT14}
T.~Barnet-Lamb, T.~Gee, D.~Geraghty, and R.~Taylor,
\newblock \emph{Potential automorphy and change of weight},
\newblock Ann. of Math. (2) \textbf{179} (2014), no.~2, 501--609.

\bibitem[BH26]{BH26}
G.~B\"ockle and C.-Y.~Hui,
\newblock \emph{On coefficients, potentially abelian quotients, and residual
irreducibility of compatible systems},
\newblock arXiv:2602.16452 [math.NT], 2026.

\bibitem[Dai25]{Dai25}
B.~Dai,
\newblock \emph{On irreducibility of certain low dimensional automorphic
Galois representations},
\newblock arXiv:2510.12496 [math.NT], 2025.

\bibitem[Dai26a]{Dai26a}
B.~Dai,
\newblock \emph{On irreducibility of six-dimensional compatible systems of $\mathbb{Q}$},
\newblock Preprint, arXiv:2503.04541v4 [math.NT], 2026.

\bibitem[Dai26b]{Dai26b}
B.~Dai,
\newblock \emph{Irreducibility of polarized automorphic Galois representations of type $G_2$},
\newblock Preprint, arXiv:2611.39157 [math.NT], 2026.

\bibitem[FW25]{FW25}
Z.~Feng and D.~Whitmore,
\newblock \emph{Irreducibility of polarized automorphic Galois
representations in infinitely many dimensions},
\newblock arXiv:2507.22631 [math.NT], 2025.

% \bibitem[HL24]{HL24}
% C.-Y.~Hui and W.~Lee,
% \newblock \emph{Monodromy and irreducibility of type $A_1$ automorphic Galois representations},
% \newblock To appear in Indiana Univ. Math. J., arXiv:2407.12566 [math.NT], 2024.

\bibitem[HL26]{HL26}
C.-Y.~Hui and W.~Lee,
\newblock \emph{Rectangular representations and $\lambda$-independence of
algebraic monodromy groups},
\newblock Int. Math. Res. Not. IMRN \textbf{2026} (2026), no.~8, rnag071.

\bibitem[Hui13]{Hui13}
C.-Y.~Hui,
\newblock \emph{Monodromy of Galois representations and equal-rank
subalgebra equivalence},
\newblock Math. Res. Lett. \textbf{20} (2013), no.~4, 705--728.

\bibitem[Hui18]{Hui18}
C.-Y.~Hui,
\newblock \emph{On the rationality of certain type $A$ Galois representations},
\newblock Trans. Amer. Math. Soc. \textbf{370} (2018), no.~9, 6771--6794.

\bibitem[Hui23a]{Hui23a}
C.-Y.~Hui,
\newblock \emph{Monodromy of subrepresentations and irreducibility of low degree automorphic Galois representations},
\newblock J. Lond. Math. Soc. (2) \textbf{108} (2023), no.~6, 2436--2490.

\bibitem[Hui23b]{Hui23b}
C.-Y.~Hui,
\newblock \emph{Monodromy of four-dimensional irreducible compatible systems
of $\mathbb{Q}$},
\newblock Bull. Lond. Math. Soc. \textbf{55} (2023), no.~4, 1773--1790.

\bibitem[HY26]{HY26}
C.-Y.~Hui and J.~Yu,
\newblock \emph{Determining representations from type $A$ irreducible
formal characters},
\newblock arXiv:2612.07125 [math.RT], 2026.

\bibitem[Hum75]{Hum75}
J.~E.~Humphreys,
\newblock \emph{Linear Algebraic Groups},
\newblock Graduate Texts in Mathematics, vol.~21,
Springer-Verlag, New York, 1975.

\bibitem[KS23]{KS23}
A.~Kret and S.~W.~Shin,
\newblock \emph{Galois representations for general symplectic groups},
\newblock J. Eur. Math. Soc. \textbf{25} (2023), no.~1, 75--152.

% \bibitem[Lar95]{Lar95}
% M.~Larsen,
% \newblock \emph{Maximality of Galois actions for compatible systems},
% \newblock Duke Math. J. \textbf{80} (1995), no.~3, 601--630.

\bibitem[LP92]{LP92}
M.~Larsen and R.~Pink,
\newblock \emph{On $\ell$-independence of algebraic monodromy groups in compatible systems of representations},
\newblock Invent. Math. \textbf{107} (1992), no.~3, 603--636.

\bibitem[LP95]{LP95}
M.~Larsen and R.~Pink,
\newblock \emph{Abelian varieties, $\ell$-adic representations, and $\ell$-independence},
\newblock Math. Ann. \textbf{302} (1995), no.~3, 561--579.

\bibitem[LP97]{LP97}
M.~Larsen and R.~Pink,
\newblock \emph{A connectedness criterion for $\ell$-adic Galois representations},
\newblock Israel J. Math. \textbf{97} (1997), 1--10.

% \bibitem[Lee15]{Lee15}
% T.-Y.~Lee,
% \newblock \emph{Adjoint quotients of reductive groups},
% \newblock in \emph{Autour des sch\'emas en groupes. Vol.~III},
% Panoramas et Synth\`eses, vol.~47,
% Soci\'et\'e Math\'ematique de France, Paris, 2015, 131--145.

\bibitem[OAI26]{OAI26}
OpenAI,
\newblock \emph{The Birch and Swinnerton-Dyer conjecture for
abelian varieties over number fields},
\newblock OpenAI Math preprint, 2026.

\bibitem[Pin98]{Pin98}
R.~Pink,
\newblock \emph{$\ell$-adic algebraic monodromy groups, cocharacters, and the Mumford--Tate conjecture},
\newblock J. Reine Angew. Math. \textbf{495} (1998), 187--237.

\bibitem[SFFK23]{SFFK23}
W.~Sawin, A.~Forey, J.~Fres\'an, and E.~Kowalski,
\newblock \emph{Quantitative sheaf theory},
\newblock J. Amer. Math. Soc. \textbf{36} (2023), no.~3, 653--726.

\bibitem[Ser79]{Ser79}
J.-P.~Serre,
\newblock \emph{Groupes alg\'ebriques associ\'es aux modules de Hodge--Tate},
\newblock in \emph{Journ\'ees de g\'eom\'etrie alg\'ebrique de Rennes
(Juillet 1978), III},
Ast\'erisque \textbf{65},
Soci\'et\'e Math\'ematique de France, Paris, 1979, 155--188.

\bibitem[Ser81]{Ser81}
J.-P.~Serre,
\newblock \emph{Lettres \`a Ken Ribet du 1/1/1981 et du 29/1/1981},
\newblock in \emph{\OE uvres---Collected Papers IV},
Springer-Verlag, Berlin, 2000, no.~133, 1--20.

% \bibitem[Ser92]{Ser92}
% J.-P.~Serre,
% \newblock \emph{Lie Algebras and Lie Groups:
% 1964 Lectures given at Harvard University},
% \newblock second ed., Lecture Notes in Mathematics, vol.~1500,
% Springer-Verlag, Berlin, 1992.

% \bibitem[Ser98]{Ser98}
% J.-P.~Serre,
% \newblock \emph{Abelian $\ell$-adic representations and elliptic curves},
% \newblock Revised reprint of the 1968 original, Research Notes in Mathematics, vol.~7, A K Peters, Wellesley, MA, 1998.

\bibitem[ST14]{ST14}
S.~W.~Shin and N.~Templier,
\newblock \emph{On fields of rationality for automorphic representations},
\newblock Compos. Math. \textbf{150} (2014), no.~12, 2003--2053.

% \bibitem[Ste65]{Ste65}
% R.~Steinberg,
% \newblock \emph{Regular elements of semi-simple algebraic groups},
% \newblock Publ. Math. Inst. Hautes \'Etudes Sci. \textbf{25} (1965), 49--80.

\bibitem[Web16]{Web16}
P.~Webb,
\newblock \emph{A Course in Finite Group Representation Theory},
\newblock Cambridge Studies in Advanced Mathematics, vol.~161,
Cambridge University Press, Cambridge, 2016.

\end{thebibliography}
\end{document}